\documentclass[ASNA]{USG}
\usepackage{anyfontsize}
\usepackage{colortbl}
\usepackage{xcolor}
\usepackage{tikz}
\usetikzlibrary{arrows.meta,positioning}

\newcommand{\sat}{\operatorname{sat}_\varepsilon}
\newcommand{\bbar}{\bar b}

\makeatletter
\def\@@articletype{\rule[-4\p@]{4\p@}{15\p@}\hskip0\p@
  {\arttypefont\bf\uppercase{\letterspace to 1.15\naturalwidth{\@articletype}}}}
\makeatother

\graphicspath{{./images/}{./}}

\articletype{RESEARCH ARTICLE}
\journal{Preprint submitted to arXiv.org}
\volume{0}
\copyyear{2026}
\startpage{1}
\articledoi{10.48550/arXiv.2612.XXXXX}

\begin{document}
\title{Real-time optimization of wheel slip in anti-lock braking: extremum seeking with a unilateral sliding-mode slip loop}

\author[1]{Victor Hugo Pereira Rodrigues}
\author[1]{Tiago Roux Oliveira}

\authormark{RODRIGUES and OLIVEIRA}
\titlemark{REAL-TIME OPTIMIZATION OF WHEEL SLIP IN ANTI-LOCK BRAKING}

\address[1]{\orgdiv{Department of Electronics and Telecommunication Engineering, }\orgname{State University of Rio de Janeiro (UERJ), }%
\orgaddress{\state{Rio de Janeiro, }\country{Brazil}}}

\corres{Victor Hugo Pereira Rodrigues (\email{victor.rodrigues@uerj.br})}

\fundingInfo{FAPERJ; CAPES; CNPq.}


\abstract[ABSTRACT]{The friction available to a braking wheel peaks at a slip value that depends on the road
surface and is not known in advance. For a laboratory two-wheel rig, studied in simulation,
we propose a two-loop anti-lock braking controller that searches for this peak in real time.
The outer loop is an extremum seeking scheme in which the slope of the friction curve is
estimated by least-squares regression of the reconstructed friction on the \emph{measured}
slip over one perturbation period, so that the slip excursions left by the inner loop act as
excitation rather than as disturbance. The inner loop is a sliding-mode controller that
uses only the two admissible commands of a unilateral, lagged brake actuator. The main
analytical result is an exact identity: for any slip trajectory, the regression estimate is
a scaled weighted average of the true slope over the slip values visited, plus a
reconstruction-error term. From it we derive signal-conditioned, non-local results on
finite-time entry and confinement of the estimate, without averaging or ideal sliding. They
are sufficient conditions stated on measured signals, not a stability proof of the
implemented loop: on the simulated signals they are met only in part, and the
control-authority condition of the sliding-mode result is violated during substantial
portions of the manoeuvre. In simulations with representative encoder errors, actuator
delay, parameter mismatch and friction fluctuations on five friction characteristics,
replacing demodulation by the regression, all else equal, reduces the mean
stopping-distance gap to an oracle from $4.3\%$ to $2.4\%$; the proposed design attains
$2.4\%$ (worst surface $4.1\%$), against $4.7\%$ ($8.8\%$) for the best fixed set-point and
$4.4\%$ ($7.9\%$) for a classical extremum seeking law.}

\maketitle

\section{Introduction}
An anti-lock braking system (ABS) modulates the brake torque so that the wheel slip stays
near the value at which the tyre--road friction coefficient is largest, which shortens the
stopping distance and preserves steerability \cite{savaresi2010,pretagostini2020}. Most
wheel-slip controllers regulate the slip to a set-point that is assumed to be
known \cite{harifi2008,oniz2009}; sliding-mode designs that account for wheel slip also
appear in mobile robotics \cite{korayem2021}. The optimal set-point, however, changes with the surface
and cannot be measured, so it has to be either estimated from a friction model or searched
for on line.

\newpage
Searching on line is a real-time optimization problem, and extremum seeking is the natural
tool for it. Optimum search by sliding modes was applied to ABS in the early work of
Drakunov et al.\ \cite{drakunov1995}; perturbation-based extremum seeking for wheel slip is
treated in the monograph of Ariyur and Krsti\'c \cite{ariyur2003}; numerical-optimization-based
schemes and schemes that also account for lateral forces were proposed in
\cite{zhang2007,dincmen2014}. The stability theory of the perturbation method for general
nonlinear plants is due to Krsti\'c and Wang \cite{krstic2000}, with non-local extensions in
\cite{tan2006}; recent overviews of the field are \cite{oliveira2026intro,oliveira2026csm}.
Three lines of later work bear on the present problem. Extremum seeking has been combined
with sliding modes and output feedback to obtain global real-time optimization
\cite{oliveira2011,oliveira2012}, and the case in which the sign of the Hessian is unknown
is treated in \cite{dibo2024}. Delays in the loop, which here arise from the actuator dead
time and the filters, are compensated for static maps in \cite{oliveira2017} and, more
generally, in \cite{oliveira2022book,oliveira2023arc}; no compensation is attempted in this
paper. Updates applied only at discrete instants are analysed in the event-triggered
setting in \cite{rodrigues2025}. Actuator nonlinearities in extremum seeking, such as an
input dead-zone, are considered in \cite{qiao2025}.

Estimating the gradient by least squares instead of demodulation is not new in extremum
seeking. Ryan and Speyer \cite{ryan2010} estimate gradient and Hessian with a Kalman filter
from measurements of the input and of the performance; Hunnekens et al.\
\cite{hunnekens2014} fit a first-order least-squares model to past data, without
perturbation, and prove stability for a static map; Guay and Dochain \cite{guay2015} pose
extremum seeking as the estimation of a time-varying gradient and avoid averaging;
recursive least-squares variants are studied in \cite{zengin2020}, and a set-based
gradient estimator built from the collected data is proposed in \cite{kashani2024}. The slope estimator used
here belongs to this family. In those works the regressor is the input applied to the map.
Here it is the \emph{measured} slip of a two-loop braking controller, a plant variable that
differs from the commanded slip by the tracking error of a constrained inner loop; the
deviations that a demodulation scheme must treat as disturbance then enter the regressor
and contribute to the excitation. The second addition is an analysis of the windowed
regression slope through an exact identity that holds for any slip trajectory, and
therefore also when the inner loop is not in sliding mode. The identity itself is elementary, a covariance identity combined with the mean value
theorem, and we do not claim it as new in itself; we did not find it used for the analysis of
extremum seeking in the references above, but our search of that literature was not
exhaustive.

A preliminary study \cite{ferreira2022} combined the scheme of
\cite{krstic2000} with a relay slip controller on the model of a commercial laboratory
rig \cite{inteco}. Three issues limited that result, and they are the starting point of
the present paper.\\

\begin{enumerate}
\item \emph{Equilibrium assumptions.} The theory in \cite{krstic2000} assumes that, for every
value of the parameter $\theta$, the closed-loop plant has an exponentially stable
equilibrium. During braking the wheel speeds decay to zero and a constant slip corresponds
to a ray in the state space, not to an equilibrium, so the theorem cannot be invoked for the
wheel-speed dynamics.
\item \emph{Actuator constraints.} A symmetric relay $u=\pm u_0$ on the brake torque
requires negative braking torque, which a brake cannot produce, and it ignores the lag
between the command and the torque.
\item \emph{Convergence speed.} A braking manoeuvre lasts one to four seconds. With the
classical gradient law $\dot{\hat\theta}=k\,a\sin(\omega t)\,y$ and a bounded output $|y|\le\bar\mu$ one
has $|\dot{\hat\theta}|\le k a \bar\mu$, which for small perturbation amplitudes $a$ is
far too slow to reach the optimum within the manoeuvre.
\end{enumerate}

\paragraph{Contributions} The central contribution is the second and third items; the
first is the mechanism that makes the scheme physically admissible.
(i) \emph{An admissible slip loop.} A sliding-mode slip loop with relative degree one with
respect to the actuator command, using only the two admissible command levels (brake
released, brake fully applied). Its guarantee, $\dot\lambda=c(\theta-\lambda)$ on the
manifold, is a result for the regime of sufficient control authority and serves as a
benchmark; that regime is not maintained in the reported simulations.
(ii) \emph{Extremum seeking with a measured regressor.} The slope is estimated by
least-squares regression, as in \cite{hunnekens2014}, of the reconstructed friction on the
measured slip over one perturbation period, with a bounded normalized update
\cite{scheinker2014}. No demodulation phase is needed, and the friction signal is
reconstructed from the wheel encoders and an actuator model, without differentiating the
speed of the braked wheel.
(iii) \emph{An analytical characterization of the estimator.} For any slip trajectory, the
regression slope is a weighted average of the slope of the friction curve over the slip
values visited, scaled by the regularization, plus a reconstruction-error term
(Lemma~\ref{lem:G}). On this identity rest signal-conditioned results: one-sided finite-time
entry and confinement (Theorems~\ref{th:es} and~\ref{th:mom}), confinement under a condition
on the net displacement of the estimate that tolerates instants of wrong sign
(Theorem~\ref{th:int}), sampled versions (Propositions~\ref{pr:intd} and~\ref{pr:disc}), and
conditions linking the hypotheses to the inner loop (Lemma~\ref{lem:exc}). These are not a
stability theorem for the implemented loop; their hypotheses are evaluated on the simulated
signals and what they fail to establish is identified.
(iv) \emph{A numerical study} on a corrected model: five friction characteristics, surface
transitions, Monte Carlo runs with representative imperfections, a sensitivity analysis, and
comparison with fixed set-points, a classical extremum seeking law, an oracle and, as the
controlled comparison, a design that differs from the regression only in the slope
estimator.

With respect to \cite{ferreira2022}, the controller, the analysis and all the results are
new; only the plant and the general two-loop idea are shared.

\section{Model of the test rig}
\subsection{Dynamics}
The rig \cite{inteco} consists of an upper wheel (the braked wheel, angular speed $x_1$)
pressed against a lower wheel (which emulates the vehicle, angular speed $x_2$). With
$s=\operatorname{sgn}(r_2x_2-r_1x_1)$, $s_1=\operatorname{sgn}(x_1)$,
$s_2=\operatorname{sgn}(x_2)$ the model is
\begin{align}
J_1\dot x_1 &= \phantom{-}F_n r_1 s\,\mu(\lambda) - d_1x_1 - s_1M_{10} - s_1M_1, \label{eq:x1}\\
J_2\dot x_2 &= -F_n r_2 s\,\mu(\lambda) - d_2x_2 - s_2M_{20}, \label{eq:x2}\\
\dot M_1 &= c_{31}\big(b(u)-M_1\big), \qquad
b(u)=\begin{cases} b_1u+b_2, & u\ge u_0,\\ 0, & u<u_0,\end{cases} \label{eq:M1}
\end{align}
where $M_1\ge 0$ is the brake torque, $u\in[0,1]$ is the duty cycle of the brake command,
and the normal force is
\begin{equation}\label{eq:Fn}
F_n=\frac{M_g+s_1M_1+s_1M_{10}+d_1x_1}{L\,(\sin\varphi-s\,\mu(\lambda)\cos\varphi)} .
\end{equation}
The remaining symbols are listed in Table~\ref{tab:par}. The slip is
\begin{equation}\label{eq:slip}
\lambda=\frac{r_2x_2-r_1x_1}{r_2x_2},
\end{equation}
which lies in $[0,1]$ during braking ($x_2>0$, $0\le r_1x_1\le r_2x_2$).

\begin{remark}
The tangential friction force acts with opposite signs on the two wheels, hence the minus
sign in front of $F_n r_2 s\mu$ in \eqref{eq:x2}. The corresponding equation in
\cite{ferreira2022} carries a plus sign, which is corrected here. The actuator
equation \eqref{eq:M1} was neglected there. The sign is confirmed by the energy
$E=\tfrac12J_1x_1^2+\tfrac12J_2x_2^2$: along \eqref{eq:x1}--\eqref{eq:x2},
$\dot E=-F_n\mu\,|r_2x_2-r_1x_1|-d_1x_1^2-d_2x_2^2-(M_{10}+M_1)|x_1|-M_{20}|x_2|\le0$, so the
contact dissipates energy, as it must; with a plus sign in \eqref{eq:x2} the first term would
not have a definite sign.
\end{remark}

Throughout, braking takes place in the set
\begin{equation}\label{eq:D}
\mathcal D=\{(x_1,x_2,M_1):\ x_1>0,\ x_2\ge x_{2,\min}>0,\ r_2x_2>r_1x_1,\ 0\le M_1\le \bbar\},
\qquad \bbar:=b_1+b_2,
\end{equation}
in which $s=s_1=s_2=1$ and $0<\lambda<1$. The initial condition of a braking manoeuvre,
$\lambda(0)=0$ and $M_1(0)=0$, is on the boundary of $\mathcal D$; the results below apply from
an instant $t_a>0$ at which the trajectory has entered $\mathcal D$ and the hypotheses hold,
and say nothing about the initial phase $[0,t_a)$. Define
\[
S(\lambda)=\frac{\mu(\lambda)}{L(\sin\varphi-\mu(\lambda)\cos\varphi)},\qquad
N_0(x_1)=M_g+M_{10}+d_1x_1 .
\]
Differentiating \eqref{eq:slip} and using $r_1x_1=(1-\lambda)r_2x_2$ gives
\begin{equation}\label{eq:lamdot}
x_2\,\dot\lambda=\phi_0(\lambda,x_1,x_2)+\gamma(\lambda)\,M_1,
\end{equation}
with
\begin{align}
\gamma(\lambda)&=\frac{r_1}{r_2J_1}\big(1-r_1S(\lambda)\big)-\frac{(1-\lambda)\,r_2S(\lambda)}{J_2},\label{eq:gamma}\\
\phi_0&=-\frac{r_1}{r_2J_1}\big(N_0r_1S(\lambda)-d_1x_1-M_{10}\big)
-\frac{1-\lambda}{J_2}\big(N_0r_2S(\lambda)+d_2x_2+M_{20}\big).\label{eq:phi0}
\end{align}

\begin{assumption}\label{as:gamma}
The friction coefficient $\mu:[0,1]\to[0,\bar\mu]$ is continuously differentiable,
$\sin\varphi-\bar\mu\cos\varphi>0$, and there is $\gamma_{\min}>0$ such that
$\gamma(\lambda)\ge\gamma_{\min}$ for all $\lambda\in[0,1]$.
\end{assumption}
Assumption~\ref{as:gamma} states that more brake torque produces more slip. For the rig
parameters and all friction curves used in Section~\ref{sec:sim},
$\gamma(\lambda)\in[109,134]$ (SI units).

\subsection{Friction characteristics}
The nominal friction curve supplied with the rig is
\begin{equation}\label{eq:muint}
\mu(\lambda)=\frac{w_4\lambda^{p}}{a_\mu+\lambda^{p}}+w_3\lambda^3+w_2\lambda^2+w_1\lambda .
\end{equation}
\begin{remark}\label{rem:flat}
With the manufacturer's coefficients, \eqref{eq:muint} has a \emph{local} maximum
$\mu=0.3954$ near $\lambda\approx 0.19$, decreases to $0.388$ at $\lambda\approx0.63$ and
increases again to $0.399$ at $\lambda=1$. The curve is therefore almost flat for
$\lambda>0.15$ and its global maximum is at the locked wheel. It is a poor benchmark for
peak seeking, and we complement it with curves of the Burckhardt
form \cite{burckhardt1993,kiencke2005},
$\mu(\lambda)=\kappa\,[\,c_1(1-e^{-c_2\lambda})-c_3\lambda\,]$, which have a pronounced peak
(Fig.~\ref{fig:curves}).
\end{remark}

\subsection{Friction reconstruction from wheel speeds}
The friction coefficient is not measured. It can, however, be recovered from the wheel
speeds and accelerations without any knowledge of the friction curve or of the brake torque.

\begin{lemma}\label{lem:mu}
In $\mathcal D$, let $F_t:=-(J_2\dot x_2+d_2x_2+M_{20})/r_2$. Then
\begin{equation}\label{eq:muhat}
\mu(\lambda)=\frac{F_t\,L\sin\varphi}{M_g+F_t r_1-J_1\dot x_1+F_t L\cos\varphi}.
\end{equation}
\end{lemma}
\begin{proof}
From \eqref{eq:x2}, $F_t=F_n\mu$. From \eqref{eq:x1},
$M_1=F_tr_1-d_1x_1-M_{10}-J_1\dot x_1$, so the numerator of \eqref{eq:Fn} equals
$M_g+F_tr_1-J_1\dot x_1$. Multiplying \eqref{eq:Fn} by $\mu$ gives
$F_tL(\sin\varphi-\mu\cos\varphi)=\mu\,(M_g+F_tr_1-J_1\dot x_1)$, which is \eqref{eq:muhat}.
\end{proof}
Formula \eqref{eq:muhat} needs the acceleration of the braked wheel, which is light and
driven by a switching torque. A second reconstruction avoids it by using a model of the
actuator instead: with $\hat M_1$ the solution of
\begin{equation}\label{eq:Mhat}
\dot{\hat M}_1=c_{31}\big(b(u(t-\hat\Delta))-\hat M_1\big),
\end{equation}
where $\hat\Delta$ is the nominal dead time of the actuator, \eqref{eq:Fn} and $F_t=F_n\mu$
give directly
\begin{equation}\label{eq:muhat2}
\hat\mu=\frac{F_t\,L\sin\varphi}{M_g+\hat M_1+M_{10}+d_1x_1+F_t L\cos\varphi},
\end{equation}
which requires only the acceleration of the heavy lower wheel (through $F_t$) and the known
command $u\in\{0,1\}$. It is exact when $\hat M_1=M_1$.

The wheel angles are measured by incremental encoders. Speeds and accelerations are the
states of third-order linear observers (angle, speed, acceleration) with a triple pole: a
fast one at $-\omega_o$ for each wheel, used by the inner loop, and a slow one at
$-\omega_{o2}$ for the lower wheel, used in $F_t$. Since the acceleration state of the slow
observer equals the true acceleration filtered by $\omega_{o2}^3/(s+\omega_{o2})^3$, the
signals $\hat M_1$ and $\lambda$ that enter the outer loop are passed through the same
filter, so that all the signals of the outer loop are aligned in time. A robust exact
differentiator \cite{levant2003} is an alternative that was not tested here.

\subsection{A quasi-static reference for the stopping distance}\label{sec:ideal}
Integrating \eqref{eq:x2} with $\lambda\equiv\lambda^*$ and the torque that holds this slip,
$M_1=-\phi_0/\gamma$ from \eqref{eq:lamdot}, from the initial speed gives a reference distance
$d_{\rm id}$ that ignores the actuator lag and the initial transient. It is the distance
associated with operation at the friction peak; it is not a lower bound on the stopping
distance, and it is not exactly the slip of maximum deceleration. Indeed, at constant slip
$x_1=(1-\lambda)(r_2/r_1)x_2$, and with $C_1=d_1x_1+M_{10}$, $C_2=d_2x_2+M_{20}$ and
$q(\lambda)=J_1(1-\lambda)r_2/(J_2r_1)$, \eqref{eq:x1}--\eqref{eq:Fn} give the tangential force
\[
F_t=\frac{S\,(M_g+qC_2)}{1-S\,(r_1+qr_2)},
\]
which depends on $\lambda$ through $q$ as well as through $S$, because part of the brake
torque decelerates the braked wheel itself. (Minimum-time manoeuvres of a vehicle with
bounded longitudinal acceleration are solved in \cite{bertolazzi2018}; here the bound itself
depends on the slip.) Since $q'<0$ and $\partial F_t/\partial q>0$,
the maximum of $F_t$ lies slightly to the left of $\lambda^*$. For the rig parameters and the
five curves of Section~\ref{sec:sim} the difference is between $0.0005$ and $0.019$ in slip,
and the deceleration at $\lambda^*$ is within $0.05\%$ of its maximum, so maximizing $\mu$ is
an adequate objective here; the distinction should be kept in mind for other parameter
values. The oracle used in Section~\ref{sec:sim}, which holds $\lambda^*$, is likewise a
reference and not the solution of an optimal control problem.

\section{Controller design}
\begin{figure}[t]\centering
\begin{tikzpicture}[>=Stealth,font=\small,node distance=9mm and 9mm,
 blk/.style={draw,rounded corners=2pt,minimum height=9mm,align=center,inner sep=4pt}]
\node[blk] (es) {Extremum seeking\\ \eqref{eq:es1}--\eqref{eq:proj}};
\node[blk,right=of es] (smc) {Sliding mode\\ $u\in\{0,1\}$, \eqref{eq:sigma}--\eqref{eq:u}};
\node[blk,right=of smc] (act) {Brake actuator\\ \eqref{eq:M1}};
\node[blk,right=of act] (rig) {Wheels\\ \eqref{eq:x1}--\eqref{eq:x2}};
\node[blk,below=12mm of act] (rec) {Differentiation and\\ reconstruction \eqref{eq:muhat2}};
\draw[->] (es) -- node[above]{$\theta$} (smc);
\draw[->] (smc) -- node[above]{$u$} (act);
\draw[->] (act) -- node[above]{$M_1$} (rig);
\draw[->] (rig.south) |- node[pos=.75,above]{$x_1,x_2$} (rec.east);
\draw[->] (rec.west) -| node[pos=.25,above]{$\lambda,\dot\lambda$} (smc.south);
\draw[->] ([yshift=-2.5mm]rec.west) -| node[pos=.2,below]{$\hat\mu$} (es.south);
\end{tikzpicture}
\caption{Two-loop structure: the outer loop sets the slip reference $\theta$; the inner loop
switches the brake command between released and fully applied.}\label{fig:block}
\end{figure}
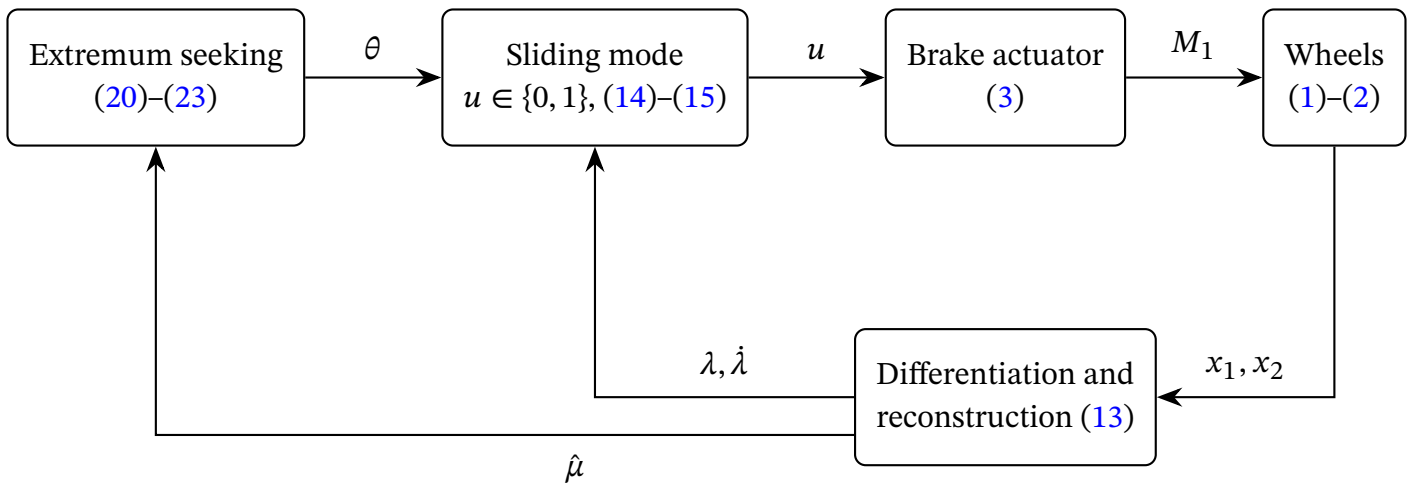

The controller has two loops (Fig.~\ref{fig:block}). The outer
loop produces a slip reference $\theta(t)$; the inner loop makes the slip follow it.

\subsection{Inner loop: unilateral sliding-mode slip control}
Sliding-mode control is the natural choice for an actuator with two command levels
\cite{utkin2009,oliveira2023book}. Three known difficulties are relevant here and are not
resolved by the simple relay used below: the input constraint \cite{toshani2018}, the
chattering caused by unmodelled actuator dynamics \cite{oliveira2022smooth}, and the use of
estimated instead of measured states \cite{nunes2014}.
Let $c>0$ and define the sliding variable
\begin{equation}\label{eq:sigma}
\sigma=c\,(\theta-\lambda)-\dot\lambda,
\end{equation}
where $\dot\lambda=-\dfrac{r_1}{r_2x_2}\dot x_1+\dfrac{r_1x_1}{r_2x_2^2}\dot x_2$ is computed
from the same speed and acceleration signals used in Lemma~\ref{lem:mu}. The control law is
\begin{equation}\label{eq:u}
u=\begin{cases}1, & \sigma>0,\\ 0, & \sigma\le 0,\end{cases}
\qquad\text{so that}\qquad b(u)\in\{0,\bbar\}.
\end{equation}
Since $\sigma$ depends on $M_1$ through \eqref{eq:lamdot}, its relative degree with respect
to $u$ is one. Differentiating \eqref{eq:lamdot} along \eqref{eq:x1}--\eqref{eq:M1},
\begin{equation}\label{eq:sigdot}
\dot\sigma=\Psi-\frac{\gamma(\lambda)\,c_{31}}{x_2}\,\big(b(u)-M_1\big),\qquad
\Psi:=c\,\dot\theta-c\,\dot\lambda-\frac{\dot\phi_0+\gamma'(\lambda)\dot\lambda M_1-\dot x_2\dot\lambda}{x_2}.
\end{equation}

Let $B=\gamma(\lambda)c_{31}/x_2>0$ and define the \emph{equivalent command}
\begin{equation}\label{eq:beq}
b_{\rm eq}=M_1+\Psi/B ,
\end{equation}
the value of $b(u)$ that makes $\dot\sigma=0$; \eqref{eq:sigdot} reads
$\dot\sigma=B\,(b_{\rm eq}-b(u))$.

\begin{assumption}[Control authority]\label{as:auth}
On the time interval $[t_a,t_1]$ the trajectory remains in $\mathcal D$, $\mu$ is
continuously differentiable along it, and there is $\eta_0>0$ such that
\begin{equation}\label{eq:auth}
\frac{\eta_0}{B}\ \le\ b_{\rm eq}\ \le\ \bbar-\frac{\eta_0}{B} .
\end{equation}
\end{assumption}
Condition \eqref{eq:auth} says that the torque level demanded by the slip dynamics lies
strictly between the two available levels, with a margin. Its left inequality reflects the
mechanism by which a brake can \emph{reduce} slip: when the brake is released, the tyre
force re-accelerates the wheel. The term $\dot\theta$ in $\Psi$ is bounded a priori by the
design of the outer loop, see \eqref{eq:thdotbound}, but it is not small: the perturbation
contributes $c\,a\,\omega\cos\omega t$ to $\Psi$, so \eqref{eq:auth} limits the product
$c\,a\,\omega$. The condition depends on the closed-loop trajectory and is not guaranteed by
the design; it is checked numerically in Section~\ref{sec:verif}.

\begin{theorem}\label{th:smc}
Consider \eqref{eq:x1}--\eqref{eq:Fn} with the control law \eqref{eq:sigma}--\eqref{eq:u} and
a Lipschitz reference $\theta(t)$ (absolutely continuous with essentially bounded
derivative, as produced by the continuous projected law \eqref{eq:proj}); \eqref{eq:sigdot} and
\eqref{eq:auth} are then understood almost everywhere. Let Assumptions~\ref{as:gamma}
and~\ref{as:auth} hold on $[t_a,t_1]$ with $t_1-t_a\ge|\sigma(t_a)|/\eta_0$. Then the manifold
$\sigma=0$ is reached at some $t_s\le t_a+|\sigma(t_a)|/\eta_0$ and a sliding mode is
maintained on it on $[t_s,t_1]$. In sliding mode,
\begin{equation}\label{eq:red}
\dot\lambda=c\,(\theta-\lambda).
\end{equation}
\end{theorem}
\begin{proof}
Let $V=\sigma^2/2$. If $\sigma>0$ then $b(u)=\bbar$ and
$\dot\sigma=B(b_{\rm eq}-\bbar)\le-\eta_0$ by \eqref{eq:auth}. If $\sigma<0$ then $b(u)=0$
and $\dot\sigma=Bb_{\rm eq}\ge\eta_0$. Hence $\dot V\le-\eta_0|\sigma|$ almost everywhere, so
$|\sigma(t)|\le\max\{0,|\sigma(t_a)|-\eta_0(t-t_a)\}$, which gives reaching within the stated
time and invariance of $\sigma=0$ in the sense of Filippov \cite{utkin2009}. Setting
$\sigma=0$ in \eqref{eq:sigma} gives \eqref{eq:red}.
\end{proof}

\begin{remark}
The reduced dynamics \eqref{eq:red} contain neither the vehicle speed nor the friction curve.
This is what makes the outer-loop analysis possible: for constant $\theta$, $\lambda=\theta$
is a globally exponentially stable equilibrium of \eqref{eq:red}, although the wheel speeds
themselves have no equilibrium during braking.
\end{remark}
Theorem~\ref{th:smc} is a statement about the ideal discontinuous law, with solutions in the
sense of Filippov, in the regime where Assumption~\ref{as:auth} holds. It is used here as a
benchmark that fixes the structure of the inner loop, not as a description of the
implementation: the implemented relay is sampled at $1$\,ms and acts through a delay and
observers, and in the reported runs Assumption~\ref{as:auth} fails during substantial
portions of the manoeuvre (Section~\ref{sec:verif}). The results of
Sections~\ref{sec:ident} and~\ref{sec:conv} do not use it. The following bound quantifies
the effect of a pure switching delay; it is not a sampled-data robustness result.

\begin{proposition}\label{pr:delay}
Let the applied command be $u(t)=1$ if $\sigma(t-\delta(t))>0$ and $u(t)=0$ otherwise, with
a delay $0\le\delta(t)\le\Delta_d$. Let Assumption~\ref{as:auth} hold on $[t_a,t_1]$ and let
$|\dot\sigma|\le\bar\Sigma$ there. If $\sigma$ vanishes at some $t_c\in[t_a,t_1]$, then
$|\sigma(t)|\le\bar\Sigma\Delta_d$ on $[t_c,t_1]$, the slip satisfies
$\dot\lambda=c(\theta-\lambda)-\sigma$, and the difference $e$ between $\lambda$ and the
solution of \eqref{eq:red} with the same reference obeys
\[
|e(t)|\le e^{-c(t-t_c)}|e(t_c)|+\frac{\bar\Sigma\Delta_d}{c}\big(1-e^{-c(t-t_c)}\big),\qquad t\in[t_c,t_1].
\]
\end{proposition}
\begin{proof}
Suppose $\sigma(t^*)>\bar\Sigma\Delta_d$ for some $t^*>t_c$ (the negative case is symmetric),
and let $t_0'\ge t_c$ be the last zero of $\sigma$ before $t^*$, so $\sigma>0$ on
$(t_0',t^*]$. Since $|\dot\sigma|\le\bar\Sigma$, $\sigma\le\bar\Sigma\Delta_d$ on
$[t_0',t_0'+\Delta_d]$, hence $t^*>t_0'+\Delta_d$. For $t\in(t_0'+\Delta_d,t^*]$ the delayed
argument $t-\delta(t)$ lies in $(t_0',t]$, where $\sigma>0$, so the applied command is
$u=1$ and $\dot\sigma\le-\eta_0$ by Assumption~\ref{as:auth}. Then
$\sigma(t^*)\le\sigma(t_0'+\Delta_d)\le\bar\Sigma\Delta_d$, a contradiction. The estimate on
$e$ follows from $\dot e=-ce-\sigma$.
\end{proof}
\begin{remark}
By \eqref{eq:sigdot}, $\bar\Sigma$ contains the term $\gamma c_{31}\bbar/x_2$, so the bound
grows as the vehicle slows down, so a larger slip ripple is to be expected at the end of the
manoeuvre. The proposition covers a pure, bounded switching delay only; it does not cover the lag of
the observers, which acts on the measured $\sigma$, nor a failure of Assumption~\ref{as:auth}.
\end{remark}

\subsection{Outer loop: extremum seeking with a regression slope}
Let $y=\hat\mu$ be the reconstructed friction and $\lambda_m$ the measured slip, aligned in
time with $y$. Let $T=2\pi/\omega$ be the perturbation period and, for signals $p,q$,
\[
\langle p\rangle(t)=\frac1T\int_{t-T}^{t}p(s)\,ds,\qquad
\operatorname{cov}(p,q)=\langle pq\rangle-\langle p\rangle\langle q\rangle .
\]
With design constants $a,k,\varepsilon>0$ and $d_0\ge0$ (and $D>0$ whenever $d_0=0$),
\begin{align}
\theta(t)&=\hat\theta(t)+a\sin\omega t, \label{eq:es1}\\
\xi(t)&=\frac{\operatorname{cov}(\lambda_m,y)(t)}{\operatorname{cov}(\lambda_m,\lambda_m)(t)+d_0}, \label{eq:es3}\\
\dot{\hat\theta}&=k\,\sat(\xi),\qquad \sat(\xi):=\frac{\xi}{\sqrt{\xi^2+\varepsilon^2}} . \label{eq:es4}
\end{align}
The signal $\xi$ is the least-squares slope of the friction against the slip over one
perturbation period; $d_0$ regularizes the division. The update \eqref{eq:es4} moves
$\hat\theta$ uphill at a speed close to $k$ when $|\xi|\gg\varepsilon$ and reduces to an
integrator of gain $k/\varepsilon$ near the optimum. The estimate is kept in $\mathcal P=[\theta_{\min},\theta_{\max}]$ by projection: the law
actually used is
\begin{equation}\label{eq:proj}
\dot{\hat\theta}=\Pi_{\mathcal P}\big(\hat\theta,\,k\,\sat(\xi)\big),\qquad
\Pi_{\mathcal P}(\vartheta,v)=\begin{cases}0,&\vartheta=\theta_{\min},\ v<0,\\ 0,&\vartheta=\theta_{\max},\ v>0,\\ v,&\text{otherwise,}\end{cases}
\end{equation}
so that $\hat\theta$ is Lipschitz with constant $k$ and \eqref{eq:es4} holds whenever the
projection is inactive. In discrete time $T$ is an integer number of samples, the update is
applied every $T_s$ with the corresponding clipping, and adaptation starts once the window
is full. Note that
\begin{equation}\label{eq:thdotbound}
|\dot\theta|\le k+a\omega ,
\end{equation}
which is the a priori bound used in Assumption~\ref{as:auth}.

\begin{remark}\label{rem:why}
Two earlier versions of the outer loop are kept in Section~\ref{sec:sim} for comparison.
The classical scheme \cite{krstic2000} demodulates the output with the perturbation and uses
first-order filters; while $\hat\theta$ moves, these leave a ripple at the perturbation
frequency that is comparable with the mean of the slope estimate. Replacing them by
one-period moving averages removes the ripple, but demodulation with the \emph{reference}
perturbation still treats the slip oscillations produced by the inner loop as a
disturbance and requires a phase compensation. The regression \eqref{eq:es3} uses the
\emph{measured} slip as regressor: every slip excursion, including the limit cycle of a
delayed sliding mode, becomes excitation, and no demodulation phase has to be tuned.
\end{remark}

\section{Analysis of the outer loop}
The analysis has three levels. \emph{Estimator:} identities for the regression slope that
hold for any slip trajectory (Section~\ref{sec:ident}). \emph{Signal-conditioned entry and
confinement:} if bands and moments of the measured signals satisfy stated hypotheses, the
estimate enters and stays in an explicit interval on a finite horizon
(Theorems~\ref{th:es} and~\ref{th:mom}). \emph{Aggregate behaviour:} the same conclusion
from a condition on the net displacement of the estimate over a few periods
(Theorem~\ref{th:int}). Section~\ref{sec:suff} relates the hypotheses to the inner loop.
The hypotheses of the second and third levels are on closed-loop signals: they can be
checked on data, but they are not derived here from the plant and controller parameters, so
the results are sufficient conditions and not a closed-loop stability theorem.

\subsection{The regression slope is a weighted average of the true slope}\label{sec:ident}
\begin{lemma}\label{lem:G}
Let $\lambda_m$ be continuous on the window $[t-T,t]$ with values in an interval on which
$h$ is continuously differentiable, let $y=h(\lambda_m)+n$ with $n$ bounded, and let
$D=\operatorname{cov}(\lambda_m,\lambda_m)$. Then
\begin{equation}\label{eq:ident}
\begin{aligned}
\operatorname{cov}(\lambda_m,h(\lambda_m))&=\frac{1}{2T^2}\int_{t-T}^{t}\!\!\int_{t-T}^{t}
\big(\lambda_m(s)-\lambda_m(q)\big)^2\,H\big(\lambda_m(s),\lambda_m(q)\big)\,ds\,dq,\\
H(v,w)&=\int_0^1h'\big(w+\tau(v-w)\big)\,d\tau .
\end{aligned}
\end{equation}
Consequently, if $h'\ge m>0$ on the interval $[\min\lambda_m,\max\lambda_m]$ visited in the
window and
\begin{equation}\label{eq:beta}
|\operatorname{cov}(\lambda_m,n)|\le\beta\,D ,
\end{equation}
then
\begin{equation}\label{eq:xilow}
\xi(t)\ \ge\ \frac{(m-\beta)\,D}{D+d_0},
\end{equation}
and if $h'\le-m<0$ there, then $\xi(t)\le-(m-\beta)D/(D+d_0)$. If $|n|\le\bar n$, then
\eqref{eq:beta} holds with $\beta=\bar n/\sqrt D$.
\end{lemma}
\begin{proof}
For any two signals,
$\operatorname{cov}(p,q)=\frac{1}{2T^2}\iint(p(s)-p(r))(q(s)-q(r))\,ds\,dr$. With
$p=\lambda_m$, $q=h(\lambda_m)$ and $h(v)-h(w)=(v-w)H(v,w)$ this is \eqref{eq:ident}; the same
formula with $q=\lambda_m$ gives $D=\frac1{2T^2}\iint(\lambda_m(s)-\lambda_m(r))^2ds\,dr$. If
$h'\ge m$ on the visited interval then $H\ge m$, so
$\operatorname{cov}(\lambda_m,h(\lambda_m))\ge mD$, and \eqref{eq:xilow} follows from
\eqref{eq:beta} after division by $D+d_0$; the other case is symmetric. The last statement
is the Cauchy--Schwarz inequality, $|\operatorname{cov}(\lambda_m,n)|\le\sqrt D\,\bar n$.
\end{proof}
For $n=0$, $d_0=0$ and $D>0$ the identity says that $\xi$ is an average of $h'$ with respect
to a probability measure supported on the interval of slip values visited during the
window. Nothing is assumed about the shape of the trajectory: the perturbation need not be
sinusoidal, its centre need not be constant, and the inner loop need not be in sliding mode.
This is why the slip oscillations produced by the inner loop act as excitation. The constant
$\beta$ in \eqref{eq:beta} is the largest slope error that the reconstruction error can
introduce; it measures how much $n$ is \emph{correlated} with the slip, not how large it is,
and the amplitude bound $\bar n/\sqrt D$ corresponds to the worst possible alignment.

\paragraph{Sinusoidal special case} If $\lambda_m(s)=\bar\theta+A\sin(\omega s-\psi)$ on
a window of one period and $n=0$, \eqref{eq:ident} reduces to $\xi=\kappa_0G_A(\bar\theta)$
(with $n\neq0$ the term $\operatorname{cov}(\lambda_m,n)/(A^2/2+d_0)$ is added), with
\begin{equation}\label{eq:G}
G_A(\theta)=\int_{-A}^{A}h'(\theta+z)\,K_A(z)\,dz,\qquad
K_A(z)=\frac{2}{\pi A^2}\sqrt{A^2-z^2},\qquad \kappa_0=\frac{A^2/2}{A^2/2+d_0},
\end{equation}
that is, the slope averaged with a semicircular kernel of unit mass, which weighs the
centre of the excursion most. This follows from $\operatorname{cov}(\lambda_m,h(\lambda_m))
=\frac{A}{2\pi}\int_0^{2\pi}h(\bar\theta+A\sin\phi)\sin\phi\,d\phi$, an integration by parts
and the change of variable $z=A\sin\phi$.

\paragraph{Moment form} A second exact representation refers the slope to the \emph{mean}
slip of the window. Let $\bar\lambda=\langle\lambda_m\rangle$, $z=\lambda_m-\bar\lambda$ and,
for $D>0$,
\begin{equation}\label{eq:bh}
b_h(t)=\frac{\operatorname{cov}(\lambda_m,h(\lambda_m))}{D}-h'(\bar\lambda),
\qquad\text{so that}\qquad
\xi=\frac{D}{D+d_0}\Big[h'(\bar\lambda)+b_h+\frac{\operatorname{cov}(\lambda_m,n)}{D}\Big].
\end{equation}
If $h$ is three times continuously differentiable with $|h'''|\le M_3$ on the visited
interval, a Taylor expansion of $h(\bar\lambda+z)$ and $\langle z\rangle=0$ give
\begin{equation}\label{eq:bhbound}
|b_h|\le\frac{|h''(\bar\lambda)|}{2}\,\frac{|\langle z^3\rangle|}{D}+\frac{M_3}{6}\,\frac{\langle z^4\rangle}{D} .
\end{equation}
For a quadratic map the second term vanishes and
$b_h=h''\langle z^3\rangle/(2D)$ exactly: if the slip excursion is symmetric about its mean,
the regression returns the slope at the mean slip, scaled by $D/(D+d_0)$ and up to the
reconstruction term $\operatorname{cov}(\lambda_m,n)/(D+d_0)$, even when the window contains
slip values on both sides of the peak.

\paragraph{Discrete time} With sample means over the $N$ samples of a window, the identity
$\operatorname{cov}_N(p,q)=\frac{1}{2N^2}\sum_{i,j}(p_i-p_j)(q_i-q_j)$ holds verbatim, so
the identity \eqref{eq:ident}, the bounds \eqref{eq:beta}--\eqref{eq:xilow} and the moment
form \eqref{eq:bh}--\eqref{eq:bhbound} are valid exactly for the regression as implemented,
with integrals replaced by sums. The sinusoidal special case \eqref{eq:G} is the exception:
for a sampled sinusoid the sum is a quadrature of the kernel integral and equals it only
approximately. None of the results below uses \eqref{eq:G}.

\subsection{Convergence under hypotheses on the measured signals}\label{sec:conv}
\begin{assumption}[Unimodality]\label{as:peak}
$J$ is a compact interval on which $h:=\mu$ is continuously differentiable, and there is
$\lambda^*$ in the interior of $J$ with $h'(\lambda)>0$ for $\lambda<\lambda^*$ and
$h'(\lambda)<0$ for $\lambda>\lambda^*$ in $J$. The projection interval satisfies
$\lambda^*\in[\theta_{\min},\theta_{\max}]\subset J$.
\end{assumption}
Only unimodality on the search interval is required, which matters in view of
Remark~\ref{rem:flat}; the projection of $\hat\theta$ does not by itself keep the slip in
$J$, which is why this is part of the hypotheses below. Friction curves are markedly
asymmetric, steep on the rising side and flat on the falling side, so the two sides are
treated separately. For $\rho\ge0$ let
\begin{equation}\label{eq:m}
m^-_\rho=\min\{h'(\lambda):\ \lambda\in J,\ \lambda\le\lambda^*-\rho\},\qquad
m^+_\rho=\min\{-h'(\lambda):\ \lambda\in J,\ \lambda\ge\lambda^*+\rho\},
\end{equation}
whenever the corresponding sets are non-empty.

\begin{theorem}\label{th:es}
Let Assumption~\ref{as:peak} hold. Suppose that on $[t_b-T,t_1]$, with $t_b\le t_1$,
\begin{enumerate}
\item[(H1)] $y=h(\lambda_m)+n$, $\lambda_m$ is continuous with values in $J$, and
\eqref{eq:beta} holds on every window;
\item[(H2)] \emph{tracking band:} $|\lambda_m(t)-\hat\theta(t)|\le R_0$;
\item[(H3)] \emph{excitation:} $D(t)\ge D_{\min}>0$ for $t\in[t_b,t_1]$.
\end{enumerate}
Let $R=R_0+kT$ and $\kappa=D_{\min}/(D_{\min}+d_0)$.
\begin{enumerate}
\item \emph{Rising side.} If $r_->R$ and $m^-_{r_--R}>\beta$, then for almost every
$t\in[t_b,t_1]$ with $\hat\theta(t)\le\lambda^*-r_-$,
$\ \dot{\hat\theta}(t)\ge k\,\sat\big(\kappa\,(m^-_{r_--R}-\beta)\big)=:v_-$. Hence
$\hat\theta(t)\ge\lambda^*-r_-$ for all
$t\in[t_b+\max\{0,\lambda^*-r_--\hat\theta(t_b)\}/v_-,\ t_1]$.
\item \emph{Falling side.} If $r_+>R$ and $m^+_{r_+-R}>\beta$, then for almost every
$t\in[t_b,t_1]$ with $\hat\theta(t)\ge\lambda^*+r_+$,
$\ \dot{\hat\theta}(t)\le-k\,\sat\big(\kappa\,(m^+_{r_+-R}-\beta)\big)=:-v_+$. Hence
$\hat\theta(t)\le\lambda^*+r_+$ for all
$t\in[t_b+\max\{0,\hat\theta(t_b)-\lambda^*-r_+\}/v_+,\ t_1]$.
\item When both hold, $\hat\theta$ enters the interval $[\lambda^*-r_-,\lambda^*+r_+]$ and
remains in it, and then the \emph{measured} slip satisfies
$\lambda^*-r_--R_0\le\lambda_m\le\lambda^*+r_++R_0$.
\end{enumerate}
The statements are void if the indicated times exceed $t_1$.
\end{theorem}
\begin{proof}
Fix $t\in[t_b,t_1]$ with $\hat\theta(t)\ge\lambda^*+r_+$. Because $|\dot{\hat\theta}|\le k$,
$\hat\theta(s)\ge\hat\theta(t)-kT$ on $[t-T,t]$, and by (H2)
$\lambda_m(s)\ge\hat\theta(t)-kT-R_0\ge\lambda^*+(r_+-R)$ there. The whole window therefore
lies to the right of $\lambda^*$, at a distance of at least $r_+-R>0$, so
$h'\le-m^+_{r_+-R}$ on the visited interval. By Lemma~\ref{lem:G},
$\xi(t)\le-(m^+_{r_+-R}-\beta)\,D/(D+d_0)$, and since $D\mapsto D/(D+d_0)$ is increasing,
(H3) gives $\xi(t)\le-\kappa(m^+_{r_+-R}-\beta)<0$. As $\sat$ is odd and increasing,
$\dot{\hat\theta}(t)\le-v_+$ wherever the projection is inactive; the projection onto an
interval that contains $\lambda^*$ can only act at $\theta_{\max}$ here and does not oppose
a decrease. The time bound follows by integration, and the set
$\{\hat\theta\le\lambda^*+r_+\}$ is invariant because $\hat\theta$ is Lipschitz and decreases
whenever it is at or beyond the boundary. Item~1 is symmetric, and item~3 follows from (H2).
\end{proof}

\begin{remark}[Amplitude form]
If only $|n|\le\bar n$ is known, $\beta$ may be replaced by $\bar n/\sqrt{D_{\min}}$: the
function $D\mapsto(mD-\bar n\sqrt D)/(D+d_0)$ is non-decreasing wherever $m\sqrt D\ge\bar n$,
since its derivative with respect to $x=\sqrt D$ has numerator
$\bar nx^2+2md_0x-\bar nd_0\ge\bar nx^2+\bar nd_0$ there, so no upper bound on $D$ is needed.
\end{remark}

The requirement $r_\pm>R_0+kT$ comes from asking the whole window to lie on one side of the
peak. The moment form \eqref{eq:bh} removes it.

\begin{theorem}\label{th:mom}
Let Assumption~\ref{as:peak}, \emph{(H1)} and \emph{(H3)} hold on $[t_b-T,t_1]$, and suppose in
addition that for $t\in[t_b,t_1]$ the window mean $\bar\lambda(t)$ lies in $J$ and
\begin{enumerate}
\item[(H2$'$)] $|\bar\lambda(t)-\hat\theta(t)|\le B_0$;
\item[(H4)] $|b_h(t)|\le B_h$, with $b_h$ defined in \eqref{eq:bh}.
\end{enumerate}
Then the conclusions 1 and 2 of Theorem~\ref{th:es} hold with $R$ replaced by $B_0$ and
$\beta$ replaced by $\beta+B_h$.
\end{theorem}
\begin{proof}
Let $\hat\theta(t)\ge\lambda^*+r_+$ with $r_+>B_0$. By (H2$'$),
$\bar\lambda(t)\ge\lambda^*+(r_+-B_0)$, so $h'(\bar\lambda)\le-m^+_{r_+-B_0}$. By \eqref{eq:bh},
(H4) and \eqref{eq:beta}, $\xi\le-\frac{D}{D+d_0}\big(m^+_{r_+-B_0}-B_h-\beta\big)$, and the
rest is as in the proof of Theorem~\ref{th:es}.
\end{proof}

Theorems~\ref{th:es} and~\ref{th:mom} require the update to have the right sign at every
instant outside the target interval. The next result replaces this by a condition on the
net displacement of the estimate over windows of length $W$, which tolerates instants at
which the sign is wrong.

\begin{theorem}[Integral sign condition]\label{th:int}
Let $\hat\theta$ be Lipschitz with constant $k$ on $[t_b,t_1]$, let $L<U$ and $W>0$.
\begin{enumerate}
\item Suppose there is $\nu_->0$ such that
$\hat\theta(t+W)-\hat\theta(t)\ge\nu_-W$ for every $t$ with $[t,t+W]\subset[t_b,t_1]$ and
$\hat\theta(s)\le L$ for all $s\in[t,t+W]$. Let
$t_{e,-}=t_b+W\lceil\max\{0,L-\hat\theta(t_b)\}/(\nu_-W)\rceil$ and suppose $t_{e,-}\le t_1$.
Then $\hat\theta$ enters the set $\{\hat\theta\ge L\}$ at some $\tau_-\le t_{e,-}$, and for
$t\ge\tau_-$: $\ \hat\theta(t)\ge L-kW/2$ if $t\le t_1-W$, and $\hat\theta(t)\ge L-kW$ if
$t\le t_1$.
\item Suppose there is $\nu_+>0$ such that
$\hat\theta(t+W)-\hat\theta(t)\le-\nu_+W$ for every such $t$ with $\hat\theta(s)\ge U$ on
$[t,t+W]$. Let $t_{e,+}=t_b+W\lceil\max\{0,\hat\theta(t_b)-U\}/(\nu_+W)\rceil\le t_1$. Then
$\hat\theta$ enters $\{\hat\theta\le U\}$ at some $\tau_+\le t_{e,+}$, and for $t\ge\tau_+$:
$\ \hat\theta(t)\le U+kW/2$ if $t\le t_1-W$, and $\hat\theta(t)\le U+kW$ if $t\le t_1$.
\end{enumerate}
When both hold, with $t_e=\max\{t_{e,-},t_{e,+}\}$:
$\hat\theta(t)\in[L-kW/2,\,U+kW/2]$ for $t\in[t_e,t_1-W]$ and
$\hat\theta(t)\in[L-kW,\,U+kW]$ for $t\in[t_e,t_1]$, each statement being void when the
corresponding time interval is empty.
\end{theorem}
\begin{proof}
Item 1. Let $\tau_-=\inf\{t\ge t_b:\hat\theta(t)\ge L\}$. If $\hat\theta(t_b)\ge L$ then
$\tau_-=t_b=t_{e,-}$. Otherwise, as long as $\hat\theta\le L$ on consecutive windows of
length $W$ starting at $t_b$, each window raises $\hat\theta$ by at least $\nu_-W$, so
$\hat\theta$ cannot remain below $L$ on all of $[t_b,t_{e,-}]$ and $\tau_-\le t_{e,-}$.
Consider now any excursion below $L$ after $\tau_-$: it starts at some $t'\ge\tau_-$ with
$\hat\theta(t')=L$ and $\hat\theta<L$ just after $t'$ (such a $t'$ exists by continuity,
since $\hat\theta(\tau_-)\ge L$). If $t'+W\le t_1$, the excursion cannot last for the whole
window $[t',t'+W]$, since otherwise $\hat\theta(t'+W)\ge L+\nu_-W>L$; hence
$\hat\theta(t'')=L$ for some $t''\in(t',t'+W)$, and for $t\in[t',t'']$ the Lipschitz bound
applied from both ends gives $L-\hat\theta(t)\le k\min\{t-t',t''-t\}\le kW/2$. Every
$t\in[\tau_-,t_1-W]$ at which $\hat\theta<L$ belongs to such an excursion, because its
starting point satisfies $t'\le t\le t_1-W$. If $t'+W>t_1$, the excursion is shorter than
$W$ and its depth is at most $k(t_1-t')<kW$. Item 2 is symmetric.
\end{proof}
The hypotheses are stated on increments of $\hat\theta$, so they include the projection. The
relevant quantity is the window average of the \emph{normalized} update $k\,\sat(\xi)$, not
of $\xi$: the two can have opposite signs, because $\sat$ compresses large values.
Theorem~\ref{th:int} is conditional; deriving its hypothesis from properties of the
regression and of the plant is open. It is checked a posteriori in Section~\ref{sec:verif}.
A sampled sequence can cross $L$ without taking that value, so the sampled case needs its
own statement.

\begin{proposition}[Sampled version of Theorem~\ref{th:int}]\label{pr:intd}
Let $(\hat\theta_j)_{j_b\le j\le j_1}$ satisfy $|\hat\theta_{j+1}-\hat\theta_j|\le\delta$, let
$M\ge1$ be an integer, and suppose that $\hat\theta_{j+M}-\hat\theta_j\ge\eta_->\delta$
whenever $\hat\theta_i\le L$ for $i=j,\dots,j+M$. Then:
\begin{enumerate}
\item the first index $j_e$ with $\hat\theta_{j_e}\ge L$ satisfies
$j_e\le j_b+M\lceil\max\{0,L-\hat\theta_{j_b}\}/\eta_-\rceil$, provided this index does not
exceed $j_1$;
\item after $j_e$, any run of consecutive samples below $L$ that starts at an index
$j_0\le j_1-M$ has at most $M$ samples, and each of them satisfies
$\hat\theta_j\ge L-\delta\lfloor(M+1)/2\rfloor$.
\end{enumerate}
The symmetric statement holds above $U$.
\end{proposition}
\begin{proof}
Item 1 follows by applying the hypothesis to consecutive blocks of $M$ steps while the
samples remain below $L$. Item 2. Let $\hat\theta_{j_0-1}\ge L>\hat\theta_{j_0}$, so
$\hat\theta_{j_0}\ge L-\delta$. If $\hat\theta_i\le L$ for $i=j_0,\dots,j_0+M$, then
$\hat\theta_{j_0+M}\ge\hat\theta_{j_0}+\eta_-\ge L-\delta+\eta_->L$, a contradiction; hence
the run consists of samples $j_0,\dots,j_1'$ with $j_1'\le j_0+M-1$ and
$\hat\theta_{j_1'+1}\ge L$, so $\hat\theta_{j_1'}\ge L-\delta$. For $j_0\le j\le j_1'$,
$L-\hat\theta_j\le\delta\,(1+\min\{j-j_0,j_1'-j\})\le\delta\,(1+\lfloor(M-1)/2\rfloor)
=\delta\lfloor(M+1)/2\rfloor$.
\end{proof}
With $\delta=T_sk$, $M=W/T_s$ and $\eta_-=\nu_-W$ the depth is at most
$T_sk\lfloor(M+1)/2\rfloor$, which for the values used here ($M=300$) equals $kW/2=0.075$,
the bound of Theorem~\ref{th:int}.

\begin{proposition}[Sampled update]\label{pr:disc}
Let the estimate be updated every $T_s$ by
$\hat\theta_{j+1}=\operatorname{Proj}_{[\theta_{\min},\theta_{\max}]}[\hat\theta_j+T_sk\,\sat(\xi_j)]$,
with $\xi_j$ computed from the $N=T/T_s$ most recent samples,
$\hat\theta_{j_b}\in[\theta_{\min},\theta_{\max}]$, and let $\delta=T_sk$. Suppose
that the hypotheses of Theorem~\ref{th:es} (or of Theorem~\ref{th:mom}) hold at the sampling
instants, with sample means in place of integrals, and let $L=\lambda^*-r_-$,
$U=\lambda^*+r_+$ with $r_\pm$ satisfying the corresponding slope conditions. Then
\begin{equation}\label{eq:discstep}
\hat\theta_{j+1}-\hat\theta_j\ge\min\{T_sv_-,\ \theta_{\max}-\hat\theta_j\}\ \ \text{if }\hat\theta_j\le L,
\qquad
\hat\theta_{j+1}-\hat\theta_j\le-\min\{T_sv_+,\ \hat\theta_j-\theta_{\min}\}\ \ \text{if }\hat\theta_j\ge U .
\end{equation}
Consequently the estimate enters the enlarged interval
$\mathcal I_\delta=[L-\delta,\,U+\delta]$ in at most
$\lceil\max\{0,L-\hat\theta_{j_b}\}/(T_sv_-)\rceil$ steps from below, or
$\lceil\max\{0,\hat\theta_{j_b}-U\}/(T_sv_+)\rceil$ steps from above (provided the horizon
contains that many samples), and $\mathcal I_\delta$ is positively invariant.
\end{proposition}
\begin{proof}
The identities \eqref{eq:ident}--\eqref{eq:xilow} and \eqref{eq:bh}--\eqref{eq:bhbound} hold
for sample covariances, and $|\hat\theta_i-\hat\theta_j|\le kT$ for any two samples of one
window, so the sign arguments of Theorems~\ref{th:es} and~\ref{th:mom} give
$\xi_j\ge\kappa(m^--\beta)$, respectively $\kappa(m^--\beta-B_h)$, when $\hat\theta_j\le L$,
and the symmetric bound when $\hat\theta_j\ge U$. The unprojected step from
$\hat\theta_j\le L$ is therefore at least $T_sv_-$ and at most $\delta$; the projection can
shorten it only by clipping at $\theta_{\max}$, which gives \eqref{eq:discstep}. \emph{Entry
from below.} While $\hat\theta_j<L$, each step either raises the estimate by at least
$T_sv_-$ or clips it at $\theta_{\max}\ge\lambda^*\ge L$; in both cases, at the first index
with $\hat\theta_{j+1}\ge L$ one has $\hat\theta_{j+1}\le\hat\theta_j+\delta<L+\delta\le U+\delta$,
so $\hat\theta_{j+1}\in\mathcal I_\delta$. The estimate is not claimed to enter $[L,U]$
itself: if $\delta>U-L$ a step may jump over it. Entry from above is symmetric.
\emph{Invariance.} From $[L,U]$ a step has length at most $\delta$ and stays in
$\mathcal I_\delta$; from $[L-\delta,L)$ the step is non-negative and at most $\delta$, so it
ends in $[L-\delta,L+\delta)\subset\mathcal I_\delta$; from $(U,U+\delta]$ symmetrically.
For the gains used here $\delta=5\times10^{-4}$.
\end{proof}
The inner-loop analysis of Section~3, in contrast, is in continuous time. It does not cover
the $1$\,ms sampling of the relay, nor the fact that the sampled estimate is piecewise
constant: each update changes the reference, and hence $\sigma$, by a jump of at most
$c\,T_sk=0.06$\,s$^{-1}$.

\begin{remark}[What the theorems say]
The results are non-local, with explicit finite-time entry bounds and explicit bounds on the
subsequent confinement of the estimate, on a finite horizon.
They need no averaging theorem, no small perturbation amplitude, no perturbation that is
slow with respect to the plant, no demodulation phase and no sliding mode: the inner loop
enters only through bands and moments of measured signals, which can be checked on data.
The update gain $k$ is not required to be small. Theorems~\ref{th:es} and~\ref{th:mom} trade
two margins against each other: Theorem~\ref{th:mom} has the smaller geometric margin
($B_0$ instead of $R_0+kT$) and tolerates a window that straddles the peak, but needs the
larger slope margin ($\beta+B_h$ instead of $\beta$); which of the two gives the smaller
interval depends on the constants. Theorem~\ref{th:es} needs no smoothness beyond $C^1$ and
no control of the asymmetry of the excursion. The time bounds make explicit why convergence
from the flat side of a friction curve is slow: there $m^+$ is small.
\end{remark}
\begin{remark}[What they do not say]\label{rem:not}
Theorems~\ref{th:es} and~\ref{th:mom} are one-sided sign arguments, and a guarantee on the
rising side alone does not give convergence to a neighbourhood of the optimum. A one-sided
bound is informative only if it is tighter than the projection, that is, if
$r_-<\lambda^*-\theta_{\min}$ or $r_+<\theta_{\max}-\lambda^*$. The bounds refer to the
estimate $\hat\theta$ and, through (H2), to the measured slip; the physical slip differs from
the latter by the measurement and filtering error. Section~\ref{sec:verif} evaluates the
hypotheses with extreme values measured on the simulated signals. The sign theorems then give
a substantially informative rising-side bound on one surface and an informative falling-side
bound on one other (wet asphalt), but they do not explain why the estimate is observed
to settle close to the optimum from both sides although the instantaneous sign of the
regression slope is wrong in a sizeable fraction of the windows. The integral condition of
Theorem~\ref{th:int} is found to hold on the falling side in the exact-model runs, but it is
verified there, not derived. In particular, neither the excitation bound $D\ge D_{\min}$ nor
the bound on $\operatorname{cov}(\lambda_m,n)$ is obtained from observer or parameter-error
bounds. Theorem~\ref{th:int} states which aggregate behaviour suffices despite intermittent
wrong signs, not why the estimator produces it. The link with Lemma~\ref{lem:G} is that,
away from the projection, $\hat\theta(t+W)-\hat\theta(t)=k\int_t^{t+W}\sat(\xi)\,ds$, with
$\xi$ the weighted average slope of \eqref{eq:ident} plus the error term: the condition asks
that the window average of the normalized slope, not each value, have the right sign.
\end{remark}

\subsection{Link with the inner loop: ideal and intermittent sliding}\label{sec:suff}
The hypotheses (H2) and (H3) can be related to the inner loop without assuming a sliding
mode. Let
\[
\rho=\frac{c}{\sqrt{c^2+\omega^2}},\qquad \psi=\arctan\frac{\omega}{c},\qquad A=a\rho,
\]
be the gain and phase lag of the filter $\dot\lambda=c(\theta-\lambda)$ at the perturbation
frequency and the resulting slip amplitude, and define
\begin{equation}\label{eq:zetadef}
\zeta(t)=\lambda(t)-\hat\theta(t)-A\sin(\omega t-\psi).
\end{equation}
By the definition \eqref{eq:sigma} of the sliding variable,
$\dot\lambda=c(\theta-\lambda)-\sigma$ holds identically, on or off the manifold. Since
$A\sin(\omega t-\psi)$ is the steady-state response of the filter to $a\sin\omega t$,
\begin{equation}\label{eq:zetadyn}
\dot\zeta=-c\,\zeta-\dot{\hat\theta}-\sigma ,
\end{equation}
hence, because $|\dot{\hat\theta}|\le k$,
\begin{equation}\label{eq:zetab}
|\zeta(t)|\le e^{-c(t-t_a)}|\zeta(t_a)|+\frac kc\big(1-e^{-c(t-t_a)}\big)
+\int_{t_a}^{t}e^{-c(t-s)}|\sigma(s)|\,ds,\qquad t\ge t_a .
\end{equation}
The last term depends on how long and how far the trajectory leaves the manifold, not only
on the largest value of $|\sigma|$; it vanishes in ideal sliding mode and is at most
$\bar\sigma/c$ if $|\sigma|\le\bar\sigma$.

\begin{lemma}\label{lem:exc}
Suppose that on $[t-T,t]$, $\lambda_m=\lambda$, $|\zeta|\le\bar\zeta$ and
$|\sigma|\le\bar\sigma$. Then (H2) holds with $R_0=A+\bar\zeta$, and
\begin{equation}\label{eq:Dmin}
D(t)\ \ge\ 2E^2\quad\text{if}\quad
E:=\max\Big\{\frac A2-\frac k\omega-\frac{\bar\zeta}{\sqrt2},\ \
\frac A2-\frac{c\,\bar\zeta+\bar\sigma}{\omega}\Big\}>0 .
\end{equation}
In ideal sliding mode from $t_s$ on ($\bar\sigma=0$), the right-hand side of
\eqref{eq:zetab} is a convex combination of $|\zeta(t_s)|$ and $k/c$, so
$\bar\zeta=\max\{|\zeta(t_s)|,k/c\}$ may be used on the whole interval; if
$|\zeta(t_s)|\le k/c$ this gives $E=A/2-k/\omega$.
\end{lemma}
\begin{proof}
(H2) is \eqref{eq:zetadef}. Let $\varsigma(s)=\sin(\omega s-\psi)$, which has zero mean and
variance $1/2$ over the window. By the Cauchy--Schwarz inequality
$D\ge\operatorname{cov}(\lambda,\varsigma)^2/\operatorname{cov}(\varsigma,\varsigma)
=2\operatorname{cov}(\lambda,\varsigma)^2$. For any Lipschitz signal $p$ with
$|\dot p|\le v$, integration by parts with $C(s)=-\cos(\omega s-\psi)/\omega$, which takes
the same value $C_0$ at both ends of the window, gives
$\langle p\,\varsigma\rangle=\frac1T\int_{t-T}^{t}\dot p(s)\,(C_0-C(s))\,ds$, so
$|\langle p\,\varsigma\rangle|\le\frac{v}{\omega}\,F(b)$ with
$b=\cos(\omega t-\psi)\in[-1,1]$ and
$F(b)=\frac1{2\pi}\int_0^{2\pi}|\cos\phi-b|\,d\phi$. The integrand is not bounded by one
pointwise, but $F$ is convex and $F(\pm1)=1$, so $F\le1$ on $[-1,1]$ and
$|\langle p\,\varsigma\rangle|\le v/\omega$. \emph{First bound:}
$\operatorname{cov}(\lambda,\varsigma)=A/2+\langle\hat\theta\varsigma\rangle+\operatorname{cov}(\zeta,\varsigma)$,
with $|\langle\hat\theta\varsigma\rangle|\le k/\omega$ and
$|\operatorname{cov}(\zeta,\varsigma)|\le\bar\zeta/\sqrt2$. \emph{Second bound:} with
$p=\hat\theta+\zeta$, \eqref{eq:zetadyn} gives $\dot p=-c\zeta-\sigma$, so
$|\dot p|\le c\bar\zeta+\bar\sigma$ and
$\operatorname{cov}(\lambda,\varsigma)=A/2+\langle p\,\varsigma\rangle\ge A/2-(c\bar\zeta+\bar\sigma)/\omega$.
\end{proof}
The second bound exploits the fact that $\hat\theta$ and $\zeta$ are not independent: their
sum is driven by $\zeta$ and $\sigma$ only. Keeping the signed integral instead of bounding
it, the same integration by parts gives the identity
$\operatorname{cov}(\lambda,\varsigma)=A/2-C(t)$,
$C(t)=\frac{1}{\omega T}\int_{t-T}^{t}(c\zeta+\sigma)\,[\cos(\omega s-\psi)-\cos(\omega t-\psi)]\,ds$,
and hence $D\ge2(A/2-C)^2$ with no sign condition. More generally, for any vector $P$ of
auxiliary signals with positive definite window covariance $G$ and
$b=\operatorname{cov}(P,\lambda)$, $D\ge b^\top G^{-1}b$; the sinusoid is one choice of $P$,
and signals tied to the switching of the inner loop are others. With the in-phase and
quadrature components of the first $m$ harmonics of the perturbation, $G$ is half the
identity over a window of one period, and the bound is Bessel's inequality,
$D\ge2\sum_{\ell=1}^{m}[\operatorname{cov}^2(\lambda,\sin\ell\omega s)+\operatorname{cov}^2(\lambda,\cos\ell\omega s)]$. In ideal sliding, provided $|\zeta(t_s)|\le k/c$, the condition $E>0$ reduces to
$k<\omega A/2$: the update must be slow enough not to cancel the perturbation.
The condition $E>0$ is sufficient and conservative: it credits only the component of the
slip in phase with the ideal response, whereas the variance $D$ also collects the quadrature
component and the harmonics. This is why $E>0$ can fail while the regression remains
excited, as happens in the simulations (Section~\ref{sec:verif}).

\begin{corollary}\label{co:all}
Consider the plant \eqref{eq:x1}--\eqref{eq:Fn} with the controller
\eqref{eq:sigma}--\eqref{eq:u}, \eqref{eq:es1}--\eqref{eq:es4} with the projection \eqref{eq:proj}, $\lambda_m=\lambda$ and
$y=h(\lambda)+n$ satisfying \eqref{eq:beta}. Let Assumptions~\ref{as:gamma}, \ref{as:auth}
and~\ref{as:peak} hold on $[t_a,t_1]$, let $t_s\le t_a+|\sigma(t_a)|/\eta_0$ be the reaching
time of Theorem~\ref{th:smc}, $t_b=t_s+T\le t_1$, and let $\bar\zeta\ge\max\{|\zeta(t_s)|,k/c\}$.
Suppose in addition that $E>0$ in \eqref{eq:Dmin} with $\bar\sigma=0$, and that
$\lambda(t)\in J$ on $[t_s,t_1]$.
Then (H1) and (H2) hold on $[t_b-T,t_1]$ and (H3) on $[t_b,t_1]$, with $R_0=A+\bar\zeta$ and
$D_{\min}=2E^2$, and the
conclusions of Theorem~\ref{th:es} follow for every $r_\pm>A+\bar\zeta+kT$ that satisfies
its slope conditions.
\end{corollary}
\begin{proof}
By Theorem~\ref{th:smc}, $\sigma=0$ on $[t_s,t_1]$, so \eqref{eq:zetab} with $t_a=t_s$
gives $|\zeta|\le\bar\zeta$ there, and from $t_b$ on every regression window contains only
data posterior to $t_s$. Lemma~\ref{lem:exc} then gives (H2) and (H3), and (H1) holds by
assumption.
\end{proof}
\begin{remark}[Finite horizon and surface changes]\label{rem:trans}
All statements are on a finite interval and for $x_2\ge x_{2,\min}>0$; forward invariance
of $\mathcal D$ is not shown, and nothing is claimed once the trajectory leaves it. In
particular, the final phase below $2$\,m/s, in which the controller is switched off and the
brake fully applied (Section~\ref{sec:sim}), is included in the stopping distances but is
outside the analysis. A change of road surface
at $t_j$ is a jump of $h$. For $t\in[t_j,t_j+T)$ the regression window mixes data from two
friction curves, so (H1) need not hold for a single $h$ with the constants valid before
the change. Theorems~\ref{th:es} and~\ref{th:mom},
which do not depend on the sliding mode, apply again with the new $\lambda^*$ from
$t_b=t_j+T$, provided their hypotheses hold there. Corollary~\ref{co:all} applies again only
from one period after the manifold has been reached anew, because the jump of $\mu$ changes
$\dot\lambda$, and hence $\sigma$, discontinuously.
\end{remark}
\begin{remark}[Filtered signals]\label{rem:filt}
The signals of the outer loop are filtered for time alignment (Section~2.3). Filtering does
not commute with the nonlinear map $h$, nor with the ratio in \eqref{eq:muhat2}, and at the
perturbation frequency the alignment filter has gain $0.79$ and phase $-68^\circ$. Hence
$y=h(\lambda_m)$ does not hold exactly even with a perfect model; the discrepancy, together
with observer transients, quantization and actuator-model errors, is what $n$ represents in
(H1). Its size is measured in Section~\ref{sec:verif}.
\end{remark}

\section{Numerical study}\label{sec:sim}
\subsection{Set-up}
The full model \eqref{eq:x1}--\eqref{eq:Fn} is integrated with a fourth-order Runge--Kutta
scheme with step $0.1$\,ms. The controller runs at $T_s=1$\,ms with a zero-order hold. In all
tests the wheel angles are quantized to $2\pi/2048$\,rad (an assumed encoder resolution of $2048$ counts per revolution; Table~\ref{tab:sens}
varies it from $1024$ to $8192$) and processed by the observers of Section~2.3; the friction signal is
\eqref{eq:muhat2}. The initial speed is $70$\,km/h with zero slip and $M_1(0)=0$. Below
$2$\,m/s the controller is switched off and the brake is fully applied. Plant and controller
parameters are in Tables~\ref{tab:par} and~\ref{tab:ctrl}. The same controller parameters
are used in every test. The filter, observer and update parameters were selected on three
realizations per surface of the conditions of Section~\ref{sec:real}, disjoint from the
realizations reported below; on that set, changing any one of them by a factor of $1.4$ to
$2$ (ten for $d_0$) changed the mean gap by at most $0.4$ percentage points. The pair
$(a,k)=(0.04,\,0.5\,\mathrm{s}^{-1})$ was then chosen so that the excitation condition $E>0$
of Lemma~\ref{lem:exc} holds under ideal-sliding conditions (with $\bar\sigma=0$ and
$|\zeta(t_s)|\le k/c$); a faster pair, $(0.02,\,0.7\,\mathrm{s}^{-1})$, which violates
it, is reported for comparison in Table~\ref{tab:mc}. Since that condition presupposes ideal
sliding, which Section~\ref{sec:verif} shows does not hold, neither pair satisfies the
hypotheses needed for a guarantee on the implemented loop, and the theory does not justify
preferring one to the other. The slower pair is reported as the main design because it is
the one closer to the analysed regime; the faster pair gives a slightly smaller gap
($2.0\%$ against $2.4\%$ in Table~\ref{tab:mc}) and is a legitimate choice if only the
stopping distance matters.

\paragraph{Numerical treatment} The slip \eqref{eq:slip} is evaluated only for
$r_2x_2>10^{-6}$\,m/s and clipped to $[0,1]$. When the braked wheel reaches zero speed it is
held at rest for as long as the brake torque exceeds the friction torque, with $s_1=0$ in
\eqref{eq:Fn} as in the manufacturer's model. The run ends when the lower wheel falls below
$0.5$\,rad/s. Halving and quartering the integration step ($0.05$ and $0.025$\,ms, with the
controller at $1$\,ms) changed the stopping distance of the proposed controller and of the
oracle by less than $1$\,mm on the two surfaces tested (snow and dry cobblestone).

\begin{table}[t]\centering\small
\caption{Rig parameters used in the simulations, following the manufacturer's model \cite{inteco}. The actuator and friction-curve constants agree with values published for this rig. The mechanical constants are those commonly quoted for it, with $r_2$, $d_2$ and $M_{20}$ adjusted to match published lumped coefficients; they were not checked against a physical unit, and Table~\ref{tab:sens} includes a mismatch of $\pm20\%$ between plant and controller values.}\label{tab:par}
\begin{tabular}{llll}\toprule
$r_1,\ r_2$ & $0.0995,\ 0.099$ m & $J_1,\ J_2$ & $7.528\!\times\!10^{-3},\ 25.603\!\times\!10^{-3}$ kg\,m$^2$\\
$d_1,\ d_2$ & $1.1874\!\times\!10^{-4},\ 2.25\!\times\!10^{-4}$ kg\,m$^2$/s & $M_{10},\ M_{20}$ & $0.0032,\ 0.093$ N\,m\\
$M_g$ & $19.62$ N\,m & $L,\ \varphi$ & $0.37$ m,\ $65.61^\circ$\\
$c_{31}$ & $20.37$ s$^{-1}$ & $b_1,\ b_2,\ u_0$ & $15.24,\ -6.21,\ 0.42$\\
$w_1$ & $-0.04240011450454$ & $w_2$ & $0.00000000029375$\\
$w_3$ & $0.03508217905067$ & $w_4$ & $0.40662691102315$\\
$a_\mu$ & $0.00025724985785$ & $p$ & $2.09945271667129$\\ \bottomrule
\end{tabular}
\end{table}

\begin{table}[t]\centering\small
\caption{Controller parameters (identical in all tests).}\label{tab:ctrl}
\begin{tabular}{llll}\toprule
$c$ & $120$ s$^{-1}$ & $T$,\ $\omega$ & $0.15$ s,\ $41.9$ rad/s\\
$a$ & $0.04$ & $k,\ \varepsilon$ & $0.5$ s$^{-1}$,\ $0.2$\\
$\omega_o,\ \omega_{o2}$ & $250,\ 100$ rad/s & $d_0$ & $10^{-5}$\\
$\hat\Delta$ & $5$ ms & $\hat\theta(0)$ & $0.2$\\
$[\theta_{\min},\theta_{\max}]$ & $[0.03,\,0.6]$ & & \\ \bottomrule
\end{tabular}
\end{table}

\begin{figure}[t]\centering
\includegraphics[width=.5\linewidth]{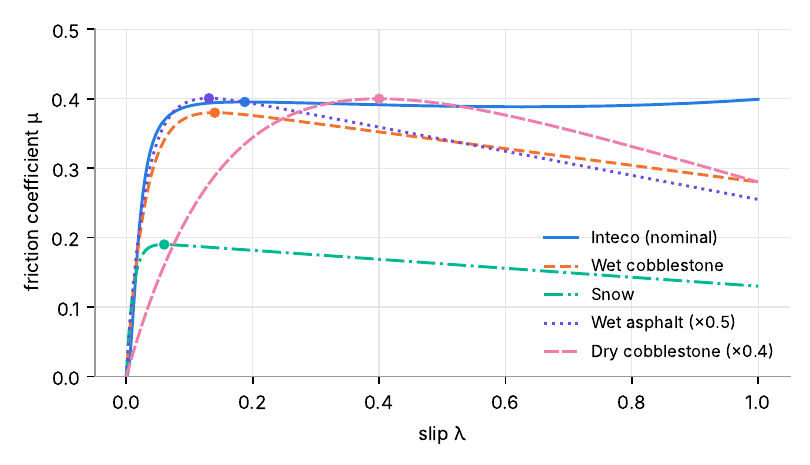}
\caption{Friction characteristics used in the study; dots mark the (local) maxima.}\label{fig:curves}
\end{figure}

\paragraph{Friction characteristics} Besides the nominal curve \eqref{eq:muint} we use
Burckhardt curves with the standard coefficients for wet cobblestone
$(0.4004,\,33.708,\,0.1204)$, snow $(0.1946,\,94.129,\,0.0646)$, wet asphalt
$(0.857,\,33.822,\,0.347)$ scaled by $\kappa=0.5$, and dry cobblestone
$(1.3713,\,6.4565,\,0.6691)$ scaled by $\kappa=0.4$ (Fig.~\ref{fig:curves}). The optimal slip
ranges from $0.06$ to $0.40$. The scaling is dictated by the rig: because the normal force
\eqref{eq:Fn} grows with the brake torque, friction coefficients above roughly $0.6$ require
more than the available $\bbar\approx9$\,N\,m to reach the peak. These curves are
hypothetical surfaces for this rig, not identified ones, and the rig parameters are those
of the manufacturer's model, not measured on a physical unit.

\paragraph{Controllers compared} All use the inner loop \eqref{eq:sigma}--\eqref{eq:u},
except the first. (a) \emph{Locked}: $u\equiv1$. (b) \emph{Fixed slip}: constant $\theta$.
(c) \emph{Classical ES}: the scheme of \cite{krstic2000}, with first-order filters,
demodulation by the reference perturbation, the friction signal \eqref{eq:muhat} and the
unnormalized law $\dot{\hat\theta}=k_g\xi$, with $a=0.02$, $\hat\theta(0)=0.2$ and $k_g=1$,
the best of $\{1,3,10\}$ on the selection set. (d) Two intermediate designs
(Remark~\ref{rem:why}) that differ \emph{only} in the slope estimator: both use the
normalized law \eqref{eq:es4} with $(a,k)=(0.02,0.7)$, the same friction signal
\eqref{eq:muhat} and the same observers, one with demodulation and one-period moving
averages, the other with the regression \eqref{eq:es3}. This pair is the controlled
comparison of the two estimators; the comparison with (c) also involves the update law and
the filters and is only indicative. (e) \emph{Proposed}: regression \eqref{eq:es3} with the friction signal
\eqref{eq:muhat2}. (f) \emph{Oracle}: $\theta=\lambda^*$ of the current surface; it is a reference, not an
optimal controller (Section~\ref{sec:ideal}). The
performance index is the distance travelled by the lower wheel until it stops, and results
are reported as the gap to the oracle, $100\,(d/d_{\rm oracle}-1)$.

\subsection{Exact model}
\begin{figure}[t]\centering
\includegraphics[width=.86\linewidth]{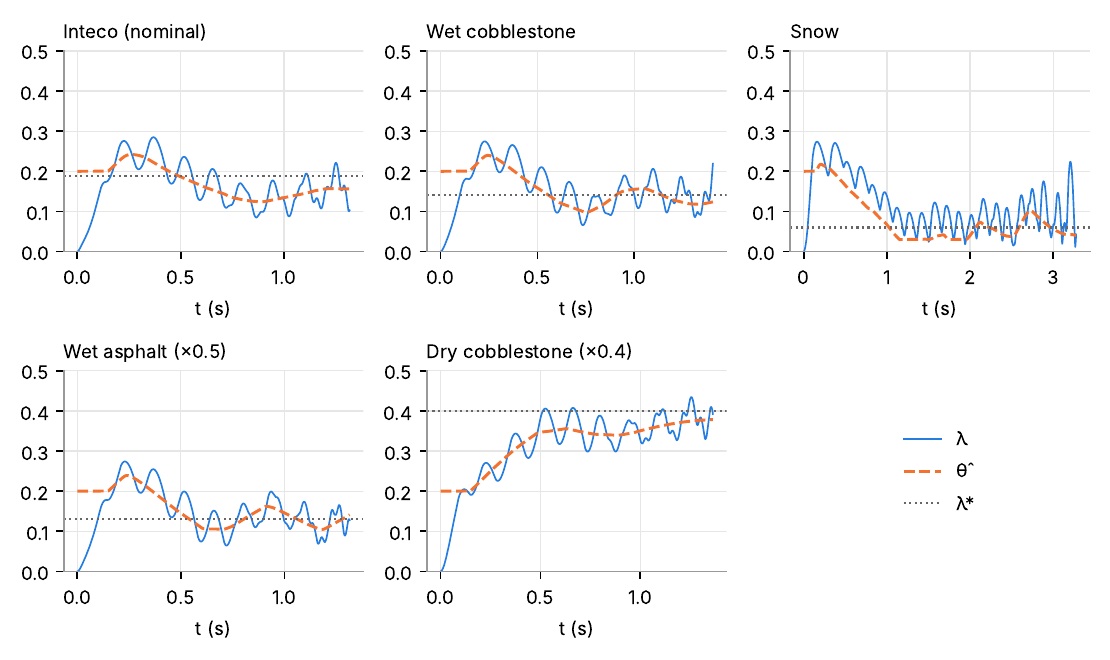}
\caption{Exact model: slip $\lambda$, estimate $\hat\theta$ and optimal slip $\lambda^*$.}\label{fig:conv}
\end{figure}

Table~\ref{tab:nom} and Fig.~\ref{fig:conv} give the results when the only imperfections are
the encoder quantization and the fact that the actuator has no dead time while the
controller assumes $\hat\Delta=5$\,ms. The estimate settles near the optimal slip on the
four peaked curves (averages for $t>1$\,s: $0.134$, $0.049$, $0.123$ and $0.368$, for
$\lambda^*=0.140$, $0.060$, $0.131$ and $0.400$). The mean gap to the oracle over the five
surfaces is $2.2\%$ and the largest is $4.4\%$ (dry cobblestone, where the estimate has to
travel from $0.2$ to $0.4$). The fixed set-point $0.2$ gives $5.4\%$ on average and $19\%$ on
dry cobblestone; the fixed set-point $0.3$ gives $4.7\%$ on average and $8.6\%$ on snow.
With respect to the locked wheel the distance is $28$--$36\%$ shorter on the four peaked
curves and $5\%$ shorter on the nominal curve, as expected from Remark~\ref{rem:flat}. The
oracle itself is $1.2$--$6.1\%$ above the quasi-static reference $d_{\rm id}$ of
Section~\ref{sec:ideal}; this part of the distance is lost to the initial transient (the
rise time of the actuator and the time the slip takes to reach the reference) and to the
tracking error of the inner loop, not to the choice of the reference slip.

\begin{table}[t]\centering\small
\caption{Exact model: stopping distance (m) from $70$\,km/h. $d_{\rm id}$: quasi-static
reference. Gap: proposed vs.\ oracle (\%).}\label{tab:nom}
\setlength{\tabcolsep}{4pt}
\begin{tabular}{lccccccccc}\toprule
Surface & $\lambda^*$ & $\mu^*$ & $d_{\rm id}$ & Locked & Fixed $0.2$ & Fixed $0.3$ & Proposed & Oracle & Gap\\ \midrule
Inteco (nominal) & 0.187 & 0.395 & 13.98 & 15.20 & 14.36 & 14.38 & 14.42 & 14.37 & 0.3 \\
Wet cobblestone & 0.140 & 0.380 & 14.76 & 21.46 & 15.44 & 15.96 & 15.49 & 15.27 & 1.4 \\
Snow & 0.060 & 0.190 & 34.31 & 50.44 & 36.41 & 37.72 & 35.69 & 34.73 & 2.8 \\
Wet asphalt ($\times0.5$) & 0.131 & 0.401 & 13.68 & 22.82 & 14.53 & 15.25 & 14.52 & 14.24 & 2.0 \\
Dry cobblestone ($\times0.4$) & 0.400 & 0.400 & 13.90 & 21.52 & 17.55 & 15.24 & 15.39 & 14.75 & 4.4 \\
\bottomrule
\end{tabular}
\end{table}

Table~\ref{tab:init} shows the effect of the initial estimate. A low initial value is costly
on the surface with the largest optimal slip ($13\%$ for $\hat\theta(0)=0.1$) and a high one
on the surfaces with a small optimal slip. The initial estimate is a tuning compromise, and
it matters because the manoeuvre is short; $0.2$, the conventional set-point, gives the
smallest mean and worst case of the three.

\begin{table}[t]\centering\small
\caption{Exact model: gap to the oracle (\%) for three initial estimates. Columns as in
Table~\ref{tab:mc}.}\label{tab:init}
\begin{tabular}{cccccccc}\toprule
$\hat\theta(0)$ & Inteco & Wet cobbl. & Snow & Wet asph. & Dry cobbl. & Mean & Worst\\ \midrule
$0.1$ & 1.4 & 1.2 & 1.4 & 1.6 & 13.2 & 3.8 & 13.2 \\
$0.2$ & 0.3 & 1.4 & 2.8 & 2.0 & 4.4 & 2.2 & 4.4 \\
$0.3$ & 0.1 & 2.9 & 4.5 & 4.2 & 1.2 & 2.6 & 4.5 \\
\bottomrule
\end{tabular}
\end{table}

\subsection{Simulation with representative imperfections}\label{sec:real}
\begin{figure}[t]\centering
\includegraphics[width=.7\linewidth]{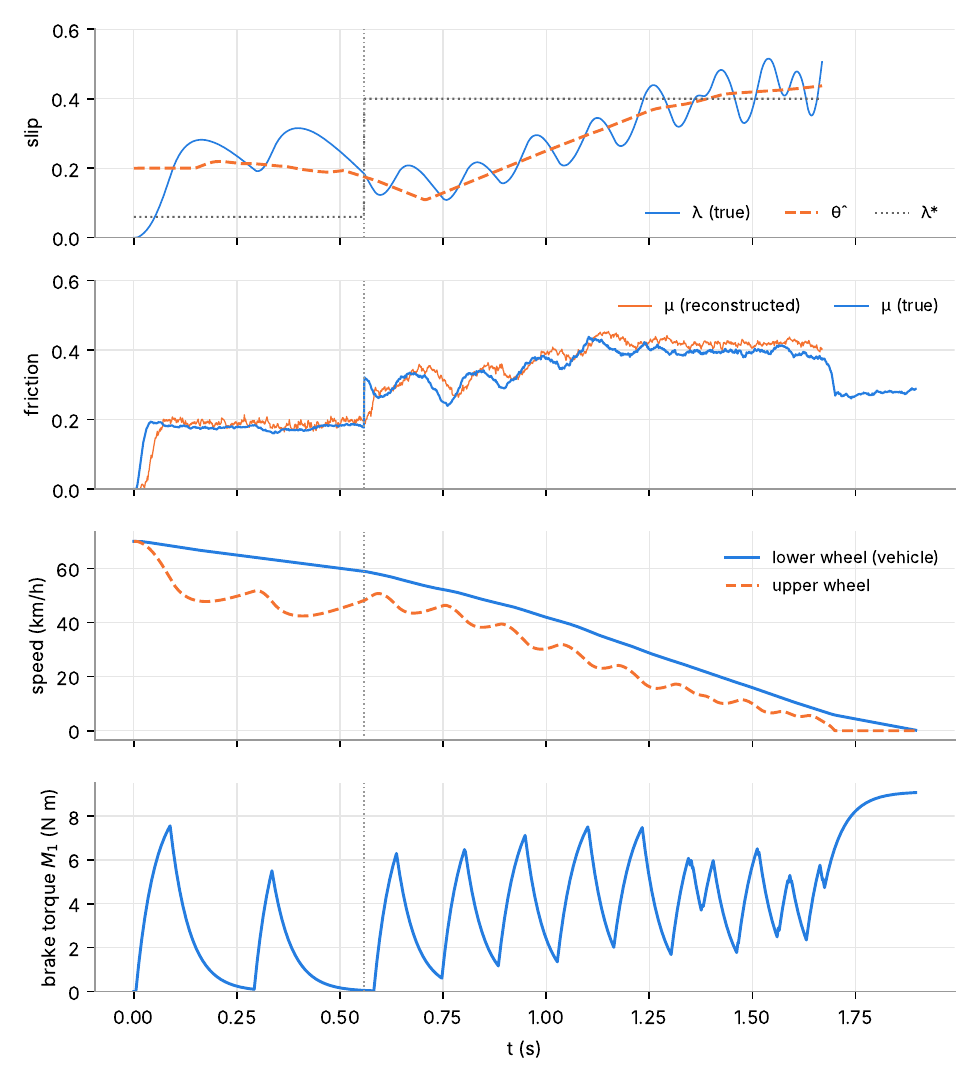}
\caption{Simulation with imperfections, one realization: change from snow to dry
cobblestone after $10$\,m (dotted vertical line).}\label{fig:real}
\end{figure}

All controllers were simulated with the following sensing, actuator and modelling
imperfections acting together. The levels are assumptions; they were not measured on the rig.
\begin{itemize}
\item \emph{Sensing:} $2048$-count encoders with a $\pm1$-count error in $10\%$ of the samples.
\item \emph{Model mismatch:} the plant values of $J_1,J_2,d_1,d_2,M_{10},M_{20},M_g,c_{31}$
and of the actuator gain are drawn independently and uniformly within $\pm10\%$ of the
values used by the controller, including those in the actuator model \eqref{eq:Mhat}.
\item \emph{Actuator:} a pure delay of $5$\,ms on the brake command.
\item \emph{Road:} the friction coefficient is multiplied by $1+w(t)$, with $w$ an
Ornstein--Uhlenbeck process of standard deviation $0.03$ and correlation time $50$\,ms.
\end{itemize}
The friction fluctuation is neither bounded nor differentiable, so these runs are a
numerical robustness test and not a verification of the deterministic hypotheses of
Sections~3 and~4. Twenty realizations were run per surface, and each realization was applied to all
controllers, so the comparison is paired. Table~\ref{tab:mc} gives the mean gap to the
oracle and Table~\ref{tab:mc2} details the proposed controller; Fig.~\ref{fig:real} shows
one realization with a surface change.

\begin{table}[t]\centering\small
\caption{Simulation with imperfections, 20 realizations: mean gap to the oracle (\%) per
surface, its average over the surfaces and the worst surface.}\label{tab:mc}
\setlength{\tabcolsep}{4pt}
\begin{tabular}{lccccccc}\toprule
Controller & Inteco & Wet cobbl. & Snow & Wet asph. & Dry cobbl. & Mean & Worst\\ \midrule
Locked wheel & 5.7 & 39.6 & 44.3 & 58.7 & 45.0 & 38.7 & 58.7 \\
Fixed $0.10$ & 2.2 & 1.7 & 1.4 & 1.4 & 71.0 & 15.5 & 71.0 \\
Fixed $0.15$ & 0.3 & 0.1 & 3.2 & 0.2 & 35.2 & 7.8 & 35.2 \\
Fixed $0.20$ & -0.0 & 1.2 & 5.0 & 1.9 & 17.7 & 5.2 & 17.7 \\
Fixed $0.30$ & 0.1 & 4.5 & 8.8 & 6.8 & 3.1 & 4.7 & 8.8 \\
Fixed $0.40$ & 0.4 & 8.1 & 12.9 & 12.2 & 0.0 & 6.7 & 12.9 \\
\midrule
Classical ES & 0.1 & 3.2 & 7.9 & 4.6 & 6.0 & 4.4 & 7.9 \\
Demodulation, accel.-based $\hat\mu$ & 0.2 & 2.4 & 9.3 & 3.1 & 6.5 & 4.3 & 9.3 \\
Regression, accel.-based $\hat\mu$ & 1.3 & 2.2 & 1.7 & 2.6 & 4.1 & 2.4 & 4.1 \\
Proposed, faster gains & 0.1 & 1.5 & 3.2 & 2.2 & 3.1 & 2.0 & 3.2 \\
Proposed & 0.1 & 1.7 & 3.8 & 2.5 & 4.1 & 2.4 & 4.1 \\
\bottomrule
\end{tabular}
\end{table}

\begin{table}[t]\centering\small
\caption{Simulation with imperfections, proposed controller (mean $\pm$ standard
deviation over 20 realizations). $\hat\theta$: average for $t>1$\,s. Distances in m. Gap:
mean (worst realization), in \%.}\label{tab:mc2}
\begin{tabular}{lccccc}\toprule
Surface & $\lambda^*$ & $\hat\theta$ & Proposed & Oracle & Gap\\ \midrule
Inteco (nominal) & 0.187 & $0.237\pm0.045$ & $14.54\pm1.07$ & $14.54\pm1.06$ & 0.1 (0.2) \\
Wet cobblestone & 0.140 & $0.161\pm0.017$ & $15.72\pm1.17$ & $15.46\pm1.13$ & 1.7 (2.5) \\
Snow & 0.060 & $0.070\pm0.029$ & $36.45\pm2.74$ & $35.12\pm2.61$ & 3.8 (6.4) \\
Wet asphalt ($\times0.5$) & 0.131 & $0.155\pm0.017$ & $14.80\pm1.10$ & $14.44\pm1.06$ & 2.5 (3.4) \\
Dry cobblestone ($\times0.4$) & 0.400 & $0.400\pm0.023$ & $15.54\pm1.03$ & $14.94\pm1.04$ & 4.1 (5.7) \\
\bottomrule
\end{tabular}
\end{table}

Four facts stand out. First, no fixed set-point is good on all surfaces: the conventional
value $0.2$ loses $17.7\%$ on dry cobblestone, and the best one in hindsight, $0.3$, loses
$8.8\%$ on snow. Second, the proposed scheme has a smaller mean gap ($2.4\%$) and a smaller
worst case ($4.1\%$) than every fixed set-point and than the classical law; the largest gap
in any single realization is $6.4\%$. It is shorter than the fixed set-point $0.3$ in all
realizations on three surfaces and in $75\%$ of them on the nominal curve, and longer in all
of them on dry cobblestone, where $0.3$ happens to be close to the optimum; it is shorter
than the classical law in $60$--$100\%$ of the realizations depending on the surface.
Against the fixed value $0.2$ it wins on snow and dry cobblestone and loses by $0.1$--$0.6$
percentage points on the three surfaces whose optimal slip is close to $0.2$, which is the
price of the perturbation. Third, and this is the central numerical finding, the controlled pair of rows locates the improvement: with
the same update law and the same friction signal, demodulation gives $4.3\%$ on average and
$9.3\%$ on snow, where its estimate drifts under noise, and the regression on the measured
slip gives $2.4\%$ and $1.7\%$. The two remaining steps are smaller and separate. With the gains of the controlled pair,
$(0.02,0.7)$, replacing the acceleration-based friction signal by the actuator-model one
(row ``Proposed, faster gains'') changes the mean gap from $2.4\%$ to $2.0\%$, with gains
on four surfaces and a loss on snow ($1.7\%$ to $3.2\%$). With the actuator-model signal,
passing to the slower gains of the main design (row ``Proposed'') returns the mean gap to
$2.4\%$. The main design thus has the same mean gap as the regression row of the controlled
pair; its advantage over demodulation is that of the regression. Fourth, the estimate is biased towards larger slip by up to $0.02$ on the peaked
curves (Table~\ref{tab:mc2}), which costs little because the curves are flat to the right of
the peak; on the nominal curve, which is almost flat, the estimate wanders
($0.24\pm0.05$) without consequence for the distance.

\paragraph{Surface transitions} Table~\ref{tab:trans} gives the mean gap for abrupt surface
changes under the same conditions (ten realizations). The proposed scheme is the best of
the three in the first scenario. In the other two it is better than the fixed set-point
$0.2$ and worse than $0.3$, clearly so in the change from snow to dry cobblestone ($5.9\%$
against $1.1\%$), for which $0.3$ happens to be favourable. After a surface change the
regression window mixes two friction curves for one period (Remark~\ref{rem:trans}).

\begin{table}[t]\centering\small
\caption{Simulation with imperfections and a surface transition: mean gap to the oracle
(\%), ten realizations.}\label{tab:trans}
\begin{tabular}{lcccc}\toprule
Scenario & Locked & Fixed $0.2$ & Fixed $0.3$ & Proposed\\ \midrule
Wet cobblestone $\to$ snow at 6\,m & 39.6 & 4.0 & 7.7 & 2.7 \\
Snow $\to$ dry cobblestone at 10\,m & 41.6 & 8.8 & 1.1 & 5.9 \\
Dry cobblestone $\to$ snow at 6\,m & 37.0 & 8.9 & 7.1 & 7.4 \\
\bottomrule
\end{tabular}
\end{table}

\subsection{Sensitivity}
Table~\ref{tab:sens} changes one imperfection at a time around the conditions of
Section~\ref{sec:real} (four realizations per surface, so differences of a few tenths of a
percentage point are not significant). No single factor changes the picture: the mean gap
stays between $2.3\%$ and $3.0\%$ and the worst surface between $4.0\%$ and $5.7\%$. The
largest effects are those of an actuator dead time of $10$\,ms, twice the value assumed by
the controller, and of a friction fluctuation of $6\%$. In every condition tested the mean
gap stays below that of the best fixed set-point ($4.7\%$).

\begin{table}[t]\centering\small
\caption{Sensitivity of the proposed controller: mean gap to the oracle over the five
surfaces and worst surface (\%), four realizations per surface.}\label{tab:sens}
\begin{tabular}{lcc}\toprule
Condition & Mean & Worst\\ \midrule
Baseline (Section 5.3) & 2.6 & 4.5 \\
No actuator delay & 2.5 & 4.7 \\
Delay $10$\,ms & 3.0 & 5.2 \\
Encoder $1024$ counts & 2.7 & 5.3 \\
Encoder $8192$ counts & 2.6 & 4.3 \\
No parameter mismatch & 2.5 & 4.3 \\
Mismatch $\pm20\%$ & 2.7 & 4.7 \\
No friction fluctuation & 2.3 & 4.0 \\
Friction fluctuation $6\%$ & 2.9 & 5.7 \\
Observer $\omega_o=150$\,rad/s & 2.4 & 4.2 \\
Observer $\omega_o=400$\,rad/s & 2.7 & 4.7 \\
\bottomrule
\end{tabular}
\end{table}

\subsection{Numerical evaluation of the hypotheses}\label{sec:verif}
The results of Sections~3 and~4 are conditional. Their hypotheses were evaluated on the runs
reported above, with the gains of Table~\ref{tab:ctrl}.

\paragraph{Outer loop} The hypotheses of Theorems~\ref{th:es} and~\ref{th:mom} are uniform
bounds on the measured signals and do not require sliding. They were evaluated with the
extreme values over each exact-model run, for $t\ge0.15$\,s and all windows, with
$J=[0.02,0.6]$: the smallest window variance $D_{\min}$ of the measured slip, the largest
tracking error $R_0$, the largest distance $B_0$ between window mean and estimate, the
largest slope error $\beta=|\operatorname{cov}(\lambda_m,n)|/D$ and the largest $|b_h|$.
Since the friction curve is known in simulation, $n=y-h(\lambda_m)$ and $b_h$ are computed
exactly. Table~\ref{tab:hyp} gives these values and the smallest $r_-$ and $r_+$ for which
the slope conditions of the two theorems hold.

\begin{table}[t]\centering\small
\caption{Exact-model runs: uniform bounds measured on the signals of the outer loop, and the
resulting one-sided radii of Theorem~\ref{th:es} ($r^{(2)}_\pm$) and Theorem~\ref{th:mom}
($r^{(3)}_\pm$); ``--'': the slope condition holds nowhere on that side. Values are rounded conservatively: $D_{\min}$ down, the other bounds and the radii up; the radii are computed from the rounded bounds. For snow the radii satisfy the algebraic slope conditions but are not bounds provided by the theorems, because (H1) is violated on that surface.}\label{tab:hyp}
\setlength{\tabcolsep}{4pt}
\begin{tabular}{lccccccccc}\toprule
Surface & $10^4D_{\min}$ & $R_0$ & $B_0$ & $\beta$ & $B_h$ & $r^{(2)}_-$ & $r^{(2)}_+$ & $r^{(3)}_-$ & $r^{(3)}_+$\\ \midrule
Inteco (nominal) & $2.8$ & 0.11 & 0.05 & 0.15 & 0.03 & 0.27 & -- & 0.14 & -- \\
Wet cobblestone & $2.1$ & 0.12 & 0.06 & 0.14 & 0.11 & 0.22 & -- & 0.10 & -- \\
Snow & $1.0$ & 0.17 & 0.09 & 0.17 & 0.23 & 0.26 & -- & 0.12 & -- \\
Wet asphalt ($\times0.5$) & $2.3$ & 0.13 & 0.06 & 0.15 & 0.14 & 0.23 & 0.27 & 0.09 & -- \\
Dry cobblestone ($\times0.4$) & $2.6$ & 0.11 & 0.05 & 0.19 & 0.05 & 0.27 & 0.38 & 0.15 & -- \\
\bottomrule
\end{tabular}
\end{table}

At $t_b=0.3$\,s the estimate is already above the lower limits $\lambda^*-r_-$ on every
surface, so the entry times are zero and the results act as invariance statements.
Theorem~\ref{th:mom} gives $\hat\theta\ge0.25$ on dry cobblestone and lower limits of
$0.047$, $0.040$ and $0.041$ on the nominal, wet cobblestone and wet asphalt curves;
Theorem~\ref{th:es} gives $\hat\theta\le0.41$ on wet asphalt. Where no radius is obtained,
the projection limits are the applicable bounds. The covariance form of the noise hypothesis
is much less conservative than an amplitude bound: the median of
$|\operatorname{cov}(\lambda_m,n)|/D$ over the windows is $0.03$--$0.09$, against
$0.36$--$0.62$ for $\bar n/\sqrt D$, because the reconstruction error is only weakly
correlated with the slip. The hypothesis of Theorem~\ref{th:int} was examined with
$W=0.3$\,s on exact-model runs started from five initial estimates between $0.05$ and
$0.45$. On the falling side, every window that lies entirely beyond $\lambda^*+0.03$ shows a
net decrease of the estimate, of at least $0.05$--$0.11$ per window, on the four surfaces on
which such windows occur; Proposition~\ref{pr:intd}, with $M=300$ and
$\delta=5\times10^{-4}$, then gives $\hat\theta\le\lambda^*+0.105$ after the first entry
into $\{\hat\theta\le\lambda^*+0.03\}$. Under the conditions of Section~\ref{sec:real} the
falling-side condition holds on wet asphalt, and elsewhere $56$--$90\%$ of the windows have
the right net sign. These are evaluations on the windows visited by a finite set of runs.

\paragraph{Inner loop} The equivalent command \eqref{eq:beq}, averaged over $25$\,ms along
the exact-model runs, lies in $(0,\bbar)$ for $41$--$57\%$ of the time, depending on the
surface, because the perturbation term $c\,a\,\omega$ asks for more torque variation than
the brake provides. The sliding mode is therefore intermittent, and Theorem~\ref{th:smc},
Proposition~\ref{pr:delay} and Corollary~\ref{co:all} are not applicable to these runs. The
bound \eqref{eq:zetab}, which does not assume sliding, gives $|\zeta|\le0.07$--$0.13$ from
the measured excursions of $\sigma$, within about $10\%$ of the largest $|\zeta|$ observed.
With these values the sufficient condition $E>0$ of Lemma~\ref{lem:exc} is not met, while
the window variance of the measured slip, $D_{\min}=1.0$--$2.8\times10^{-4}$, exceeds the
value $9.6\times10^{-5}$ that the lemma gives in ideal sliding. A decomposition of the slip
over each window shows that the in-phase and quadrature components at the perturbation
frequency together carry $92$--$94\%$ of the variance in the median: the excitation is at
the perturbation frequency, with a phase that departs from the ideal one.

\section{Conclusion}
An extremum seeking scheme was proposed for real-time optimization of the wheel slip on a
laboratory ABS rig, in which the slope of the friction curve is obtained by regression on
the measured slip, so that the slip excursions left by a constrained inner loop serve as
excitation. Up to the regularization scaling and a reconstruction-error term, the
regression slope is exactly a weighted average of the true slope over the slip values
visited, for any trajectory; signal-conditioned results on entry and confinement of the
estimate follow from this identity. In simulation with representative imperfections, on
surfaces whose optimal slip ranges from $0.06$ to $0.40$, replacing demodulation by the
regression roughly halves the mean gap to an oracle, and the proposed design reaches
$2.4\%$, against $4.7\%$ for the best fixed set-point and $4.4\%$ for a classical extremum
seeking law. The analysis gives sufficient conditions and not a stability proof of the
implemented loop: the sliding mode is intermittent because the perturbation exceeds the
authority of the brake, and the hypotheses are met only in part
(Section~\ref{sec:verif}). Deriving the integral sign condition from the properties of the
regression, designing an inner loop that tracks within the actuator limits, and
experimental confirmation are the main open issues.

\bmsubsection*{Financial Disclosure}
This work was supported in part by FAPERJ, CAPES and CNPq.

\bmsubsection*{Conflicts of Interest}
The authors declare no conflicts of interest.

\bmsubsection*{Data Availability Statement}
Data sharing is not applicable to this article, as no experimental
data were collected or analysed; all results are generated by numerical simulation of the
model described in the article.

\end{document}